\documentclass[11pt,a4paper]{article}
\usepackage[T1]{fontenc}
\usepackage{lmodern}
\usepackage[margin=1in]{geometry}
\usepackage{amsmath,amssymb,amsthm,microtype,needspace,xcolor}
\usepackage{tikz}
\usetikzlibrary{arrows.meta,decorations.pathreplacing}
\definecolor{branchblue}{HTML}{2E5E8C}
\definecolor{branchgreen}{HTML}{2F7F6F}
\definecolor{branchochre}{HTML}{A56B2A}
\usepackage[colorlinks=true,linkcolor=blue!40!black,citecolor=blue!40!black,urlcolor=blue!40!black]{hyperref}
\usepackage[normalem]{ulem}
\hypersetup{pdftitle={Cores and Topological Turan Numbers of 2-Complexes},pdfauthor={Baoyan Feng, Chong Shangguan}}
\newtheorem{theorem}{Theorem}[section]
\newtheorem{lemma}[theorem]{Lemma}
\newtheorem{fact}[theorem]{Fact}

\newtheorem{conjecture}[theorem]{Conjecture}
\theoremstyle{remark}

\newcommand{\exhom}{\operatorname{ex}_{\mathrm{hom}}}
\newcommand{\Reg}{\operatorname{Reg}}
\numberwithin{equation}{section}
\title{Cores and Topological Tur\'an Numbers of 2-Complexes}
\author{Baoyan Feng and Chong Shangguan}
\date{}

\begin{document}
\maketitle
\begingroup
\renewcommand{\thefootnote}{}
\footnotetext[0]{The authors are affiliated with the Research Center for Mathematics and Interdisciplinary Sciences, Shandong University, and the Frontiers Science Center for Nonlinear Expectations, Ministry of Education, both in Qingdao 266237, China. Their email addresses are \texttt{fengbaoyan2002@163.com} and \texttt{theoreming@163.com}, respectively.}
\endgroup

\begin{abstract}
For a finite simplicial complex $X$ of dimension two, the topological Tur\'an number $\operatorname{ex}_{\mathrm{hom}}(n,X)$ is the maximum number of triangles in an $n$-vertex simplicial complex of dimension at most two containing no subcomplex homeomorphic to $X$. We prove that $\operatorname{ex}_{\mathrm{hom}}(n,X)=\Omega_X(n^{5/2})$ if and only if $X$ contains a core, namely, a nonempty pure two-dimensional subcomplex in which every edge belongs to at least two triangles. This resolves a conjecture of Sankar. If $X$ contains no such subcomplex, then $\operatorname{ex}_{\mathrm{hom}}(n,X)=o(n^{2+\varepsilon})$ for every $\varepsilon>0$. 

In proving the lower bound, we show that for every fixed finite pure two-dimensional complex $X$, the number of triangulations of $|X|$ with $f$ triangles, counted up to simplicial isomorphism, is at most exponential in $f$. This exponential enumeration bound is also of independent interest.
\end{abstract}

\section{Introduction}

An acyclic graph on $n$ vertices has at most $n-1$ edges. In 1973, S\'os, Erd\H{o}s and Brown~\cite{SEB} studied a two-dimensional analogue of this result, asking for the maximum number of edges in an $n$-vertex $3$-uniform hypergraph containing no triangulation of the $2$-sphere. They showed that this number is of order $n^{5/2}$. Motivated by their result, Linial~\cite{Linial} conjectured that the same order holds for the torus. For a general formulation of the problem, see Long, Narayanan and Yap~\cite[Problem~1.1]{LNY}.

Let $X$ be a finite simplicial complex of dimension $d\ge 1$, and write $|X|$ for its geometric realization, which is the topological space obtained by representing each simplex geometrically and gluing simplices along their common faces. A simplicial complex $T$ is called a \emph{homeomorphic copy} of $X$ if $|T|\cong|X|$, where $\cong$ denotes homeomorphism. Following~\cite{Sankar}, we define the \emph{topological Tur\'an number} $\exhom(n,X)$ to be the maximum number of $d$-dimensional faces in an $n$-vertex simplicial complex of dimension at most $d$ containing no homeomorphic copy of $X$ as a subcomplex.

When $X$ has dimension one, Mader~\cite{Mader} proved in 1967 that every graph of sufficiently large average degree contains a subdivision of any fixed graph $X$. Consequently, $\exhom(n,X)=O_X(n)$, with equality up to a constant factor whenever $X$ contains a cycle. In arbitrary dimension, Long, Narayanan and Yap~\cite{LNY} proved that for each $d\ge1$ there exists $\varepsilon_d>0$ such that $\exhom(n,X)=O_X(n^{d+1-\varepsilon_d})$ for every fixed $d$-dimensional complex $X$. For $d\ge3$, the asymptotic order remains unknown even for the $d$-sphere. Newman and Pavelka~\cite{NP} proved the upper bound $O_d(n^{d+1-2^{1-d}})$ for the $d$-sphere and obtained a lower bound conditional on an affirmative answer to Gromov's question~\cite[pp.~156--157]{Gromov} of whether the number of triangulations of the $d$-sphere, counted up to simplicial isomorphism, grows at most exponentially in the number of facets.

When $X$ has dimension two, Kupavskii, Polyanskii, Tomon and Zakharov~\cite{KPTZ} proved that $\exhom(n,X)=\Theta_X(n^{5/2})$ for every closed connected orientable surface $X$, and Sankar~\cite{SankarSurfaces} extended this result to nonorientable surfaces. For every fixed two-dimensional complex $X$, Keevash, Long, Narayanan and Scott~\cite{KLNS} proved $\exhom(n,X)=O_X(n^{14/5})$, and Sankar~\cite{Sankar} improved the exponent to $8/3$. In view of the results for closed surfaces, no universal exponent smaller than $5/2$ is possible. Keevash, Long, Narayanan and Scott conjectured that this exponent suffices.

\begin{conjecture}[{Keevash, Long, Narayanan and Scott~\cite[Conjecture~1.2]{KLNS}}]
\label{conj:KLNS}
For every fixed two-dimensional complex $X$, we have $\exhom(n,X)=O_X(n^{5/2})$.
\end{conjecture}

On the lower-bound side, Sankar proposed the following conjecture, which we resolve in this paper.

\begin{conjecture}[{Sankar~\cite[Conjecture~6.2]{Sankar}}]
\label{conj:Sankar}
For every fixed two-dimensional complex $X$ in which every edge belongs to at least two triangles, we have $\exhom(n,X)=\Omega_X(n^{5/2})$.
\end{conjecture}

\subsection{Main results}

A simplicial complex of dimension two ($2$-complex for short) is \emph{pure} if every simplex lies in a triangle. Following~\cite{ALLM}, we call a pure $2$-complex a \emph{core} if every edge belongs to at least two triangles. A core is \emph{minimal} if it contains no proper core subcomplex. Our main result characterizes the finite $2$-complexes for which the lower bound $\Omega_X(n^{5/2})$ holds.

\begin{theorem}\label{thm:main}
For every finite $2$-complex $X$,
\[
\exhom(n,X)=\Omega_X(n^{5/2})\quad\Longleftrightarrow\quad X\text{ contains a core}.
\]
If $X$ contains no core, then $\exhom(n,X)=o(n^{2+\varepsilon})$ for every $\varepsilon>0$.
\end{theorem}
Theorem~\ref{thm:main} resolves Conjecture~\ref{conj:Sankar} and establishes a gap in the possible topological Tur\'an exponents: no fixed finite $2$-complex $X$ satisfies $\exhom(n,X)=n^{\alpha+o(1)}$ for any $\alpha\in(2,5/2)$.

The upper bound in Theorem~\ref{thm:main} was previously known for the cylinder by Kupavskii, Polyanskii, Tomon and Zakharov~\cite[proof of Theorem~3.9]{KPTZ} and for both the cylinder and the M\"obius strip by Tomon~\cite[Theorem~3.18]{TomonCycles}. To prove the upper bound in general, we use the fact that a complex containing no core collapses to a graph (see Fact~\ref{fact:collapse}). We first embed a subdivision of this graph in a suitable subhypergraph of the host and then reverse the collapse sequence by successively attaching triangulated disks. We present a detailed overview for the proof of the upper bound at the beginning of Section~\ref{sec:upper}.

For the lower bound, we follow the probabilistic approach of Kupavskii, Polyanskii, Tomon and Zakharov~\cite{KPTZ}, who combined Linial's method~\cite{Linial2018} with Gao's enumeration of surface triangulations~\cite{Gao} to obtain the lower bound for closed surfaces. Sankar~\cite[Section~6.2]{Sankar} suggested extending Gao's enumeration bound to general $2$-complexes as a route to proving Conjecture~\ref{conj:Sankar}. We pursue this approach by establishing an exponential upper bound on the number of triangulations of every fixed finite pure $2$-complex. We then reduce the lower-bound problem to minimal cores and combine this enumeration bound with an alteration argument.

Let $a_X(f)$ denote the number of triangulations of $|X|$ with $f$ triangles, counted up to simplicial isomorphism. The following enumeration theorem establishes this bound for every fixed finite pure $2$-complex and is also of independent interest.

\begin{theorem}\label{thm:count}
For every finite pure $2$-complex $X$, there is a constant $A_X>1$ such that $a_X(f)\le A_X^f$ for every $f\ge1$.
\end{theorem}

The purity assumption cannot be dropped. The disjoint union of a triangle and an interval has infinitely many triangulations with one triangle, obtained by subdividing the interval. For pure $X$, we decompose each triangulation of $|X|$ into compact surfaces, possibly with boundary, whose homeomorphism types depend only on $|X|$. Given a tuple of triangular maps on these surfaces, there are only polynomially many ways to recover the original triangulation. Combining this polynomial bound with Gao's exponential enumeration bound for surfaces gives the desired result.

The rest of this paper is organized as follows. Section~\ref{sec:prelim} reviews the basic facts about collapses and local topology. Section~\ref{sec:lower} proves the lower bound in Theorem~\ref{thm:main} by an alteration argument, using the enumeration theorem proved in Section~\ref{sec:enumeration}. Section~\ref{sec:upper} proves the upper bound in Theorem~\ref{thm:main}.

\section{Preliminaries}\label{sec:prelim}

\subsection{Complexes, surfaces, and triangulations}

A simplicial complex $K$ is a family of finite vertex sets closed under taking subsets. Its elements are called \emph{simplices} or \emph{faces}. A simplex $\tau$ is a face of a simplex $\sigma$ if $\tau\subseteq\sigma$. A \emph{subcomplex} of $K$ is a subfamily of $K$ that is itself a simplicial complex. The dimension of a simplex $\sigma$ is $|\sigma|-1$, and the dimension of $K$ is the maximum dimension of its simplices. From now on, all simplicial complexes are finite and have dimension at most two. Simplices of dimensions zero, one and two are called vertices, edges and triangles, respectively. We use \emph{neighbour} in the graph-theoretic sense and \emph{neighbourhood} in the topological sense.

The \emph{relative interior} of a geometric simplex $|\sigma|$, denoted by $\operatorname{relint}|\sigma|$, consists of all points of $|\sigma|$ that do not belong to any proper face. Throughout, the interior of a simplex refers to its relative interior.

By a \emph{half-disk neighbourhood} of a point $p$, we mean an open neighbourhood homeomorphic to $\{(x,y)\in\mathbb R^2:x^2+y^2<1,\ y\ge0\}$ under a homeomorphism taking $p$ to $(0,0)$. We call $S=|K|$ a \emph{surface} if every point has an open disk or half-disk neighbourhood. Its \emph{boundary}, denoted by $\partial S$, consists of all points having half-disk neighbourhoods. A surface is \emph{closed} if $\partial S=\varnothing$. Every surface considered here is compact but need not be connected.

A \emph{triangulation} of a topological space is a simplicial complex whose geometric realization is homeomorphic to that space. A \emph{triangular map} on a surface $S$ is a decomposition of $S$ obtained by gluing triangles along pairs of edges, allowing some edges to remain unglued on $\partial S$ (see, e.g., \cite{Gao,BernardiRue}). Unlike in a simplicial triangulation, loops and multiple edges are allowed, and distinct faces may have the same vertex set. Two triangular maps are considered equivalent if there is a homeomorphism between their underlying surfaces mapping vertices, edges and faces to vertices, edges and faces, respectively.

For a simplicial complex $K$, write $V(K),E(K),F(K)$ for the sets of vertices, edges and triangles of $K$, respectively, and $v(K),e(K),f(K)$ for their respective cardinalities. The Euler characteristic $\chi(K)=v(K)-e(K)+f(K)$ is a topological invariant of $|K|$. We use the same notation for triangular maps. We write $[n]=\{1,\ldots,n\}$ and regard a finite simple graph as a simplicial complex of dimension at most one. For a subset $A$ of a topological space, we write $\overline A$ for its closure in the ambient space.

\subsection{Collapses and local topology}

For an edge $a\in E(K)$, its \emph{degree} $d_K(a)$ is the number of triangles containing $a$. An edge of degree one is called \emph{free}. If $a$ is a free edge with unique incident triangle $\sigma$, deleting $a$ and $\sigma$ is called an \emph{edge--triangle collapse}, written as $K\searrow K\setminus\{a,\sigma\}$.

We need the following basic properties of edge--triangle collapses, which will be used in both the lower- and upper-bound arguments.

\begin{fact}\label{fact:collapse}
An edge--triangle collapse preserves the Euler characteristic and the number of connected components. Every core subcomplex survives each collapse. Moreover, a finite $2$-complex $K$ contains no core if and only if every maximal sequence of edge--triangle collapses ends in a graph.
\end{fact}

\begin{proof}
An edge--triangle collapse deletes one edge and one triangle, so it preserves the Euler characteristic. It also preserves the number of connected components: if the deleted edge is $ab$ and its unique incident triangle is $abc$, the other two edges $ac$ and $bc$ remain, so the deleted edge can be replaced by the path $acb$.

If $K$ contains a core, no edge of that core can be free in $K$, since every edge of the core belongs to at least two of its triangles. Thus no collapse can delete a simplex of the core, and the core survives every sequence of collapses.

Conversely, consider a maximal sequence of edge--triangle collapses, and let $K'$ be the resulting complex. If $K'$ contains a triangle, let $K''$ be the subcomplex generated by all triangles of $K'$. Since no further collapse is possible, every edge of $K'$ belongs to either zero or at least two triangles. Hence every edge of $K''$ belongs to at least two triangles. By construction, $K''$ is nonempty and pure, so it is a core. Consequently, if $K$ contains no core, every maximal sequence of collapses ends in a graph. Together with the fact that a core survives every collapse, this proves the equivalence.
\end{proof}

For a vertex $x\in V(K)$, the \emph{link} $L_K(x)$ is the simplicial complex consisting of all simplices $\tau\in K$ such that $x\notin\tau$ and $\tau\cup\{x\}\in K$. Since $K$ has dimension at most two, $L_K(x)$ can be regarded as a graph. Its vertices are the neighbours of $x$ in $K$, and its edges correspond to the triangles containing $x$. In particular, for every $y\in V(L_K(x))$, we have $\deg_{L_K(x)}(y)=d_K(\{x,y\})$.

A point $p\in |K|$ is \emph{regular} if it has a neighbourhood homeomorphic to an open disk; otherwise, it is \emph{singular}. Let $\Reg(K)$ denote the set of regular points of $|K|$ and let $\Sigma(K)=|K|\setminus\Reg(K)$ denote the set of singular points. For an integer $q\ge1$, a \emph{$q$-page book} is obtained by identifying the diameters of $q$ half-disks. The common diameter is called the \emph{spine}. In particular, a $1$-page book is a half-disk, whereas a $2$-page book is homeomorphic to an open disk.

We also need the following local topological characterizations, which will be used to identify regular points, recognize pure complexes and cores, and characterize triangulations of surfaces.

\begin{fact}\label{fact:local}
Let $K$ be a finite $2$-complex. Then the following hold.
\begin{enumerate}
\item[\textup{(i)}] A point of $|K|$ is regular if and only if it lies in the interior of a triangle, lies in the interior of an edge of degree two, or is a vertex whose link is a cycle.
\item[\textup{(ii)}] $K$ is pure if and only if $\Reg(K)$ is dense in $|K|$.
\item[\textup{(iii)}] $K$ has a free edge if and only if some point of $|K|$ has a half-disk neighbourhood.
\item[\textup{(iv)}] $|K|$ is a compact surface, possibly with boundary, if and only if every vertex link is a cycle or a path of positive length.
\end{enumerate}
In particular, purity and the property of being a core are invariant under homeomorphism.
\end{fact}

\begin{proof}
\textup{(i)} Every point in the interior of a triangle has an open disk neighbourhood. Let $p$ lie in the interior of an edge $a$, and write $q=d_K(a)$. If $q=0$, then $p$ has an interval neighbourhood. If $q\ge1$, a sufficiently small neighbourhood of $p$ is a $q$-page book. Such a neighbourhood is homeomorphic to an open disk if and only if $q=2$.

Now let $p=v$ be a vertex. A sufficiently small neighbourhood of $v$ is a cone over $|L_K(v)|$. The local cone structure shows that $v$ has an open-disk neighbourhood if and only if $|L_K(v)|$ is homeomorphic to a circle. Since $L_K(v)$ is a finite graph, this is equivalent to $L_K(v)$ being a cycle.

\textup{(ii)} Let $U=\bigcup_{\sigma\in F(K)}|\sigma|$ be the union of the realizations of all triangles of $K$. By \textup{(i)}, $\Reg(K)\subseteq U$. Conversely, the interiors of the triangles lie in $\Reg(K)$ and are dense in their respective closed triangles, so $U\subseteq\overline{\Reg(K)}$. Since $U$ is a finite union of closed simplices, it is closed. Hence $\overline{\Reg(K)}=U$. Therefore, $\Reg(K)$ is dense in $|K|$ if and only if $U=|K|$, which is equivalent to $K$ being pure.

\textup{(iii)} By the local description in \textup{(i)}, an interior point of an edge has a half-disk neighbourhood if and only if the edge has degree one. Conversely, suppose that some point of $|K|$ has a half-disk neighbourhood. Choose a point $q$ in the relative interior of the straight boundary of this neighbourhood that is not a vertex of $K$. Since the neighbourhood is open in $|K|$, $q$ also has a half-disk neighbourhood. By the local description in \textup{(i)}, $q$ lies in the interior of an edge of degree one. Thus $K$ has a free edge.

\textup{(iv)} Suppose first that $|K|$ is a surface. By the local descriptions in the proofs of \textup{(i)} and \textup{(iii)}, every edge of $K$ has degree one or two. For each vertex $x$, choose a disk or half-disk neighbourhood $U$ of $x$ inside the conical neighbourhood described in \textup{(i)}. Radial projection maps the nonempty connected set $U\setminus\{x\}$ onto $|L_K(x)|$, so $L_K(x)$ is nonempty and connected. Since $\deg_{L_K(x)}(y)=d_K(\{x,y\})$ for every $y\in V(L_K(x))$, it follows that $L_K(x)$ is a cycle or a path of positive length.

Conversely, suppose that every vertex link is a cycle or a path of positive length. The local cone description gives an open disk or half-disk neighbourhood at every vertex. For an edge $xy$, we have $d_K(\{x,y\})=\deg_{L_K(x)}(y)\in\{1,2\}$, since every vertex of a cycle or a path of positive length has degree one or two. Thus every point in the interior of an edge also has an open disk or half-disk neighbourhood. The same holds for every point in the interior of a triangle. Hence every point of $|K|$ has an open disk or half-disk neighbourhood, so $|K|$ is a surface. Since $K$ is finite, $|K|$ is compact.

Finally, homeomorphisms preserve regular points and half-disk neighbourhoods. By \textup{(ii)}, purity is invariant under homeomorphism, and by \textup{(iii)}, the existence of a free edge is also invariant. Since a core is a nonempty pure $2$-complex with no free edges, the property of being a core is invariant under homeomorphism.
\end{proof}

\section{The lower bound}\label{sec:lower}

The lower bound in Theorem~\ref{thm:main} follows from the alteration method~\cite{AS}. Lemma~\ref{lem:persistence} reduces the problem to a minimal core $Y\subseteq X$. By Lemma~\ref{lem:minimal}, every triangulation of $|Y|$ on $v$ vertices has at least $2v-4$ triangles. Combining this inequality with the exponential enumeration bound in Theorem~\ref{thm:count}, we show that a suitable random $3$-uniform hypergraph has, in expectation, $\Theta(n^{5/2})$ hyperedges and only $O(n^2)$ homeomorphic copies of $Y$. Deleting one hyperedge from each such copy yields the desired lower bound.

\begin{lemma}\label{lem:persistence}
Let $X$ be a finite $2$-complex and let $Y\subseteq X$ be a core. If $T$ is a triangulation of $|X|$, then every homeomorphism $h:|X|\to|T|$ maps $|Y|$ onto the realization of a core subcomplex of $T$. In particular, $\exhom(n,Y)\le\exhom(n,X)$.
\end{lemma}

\begin{proof}
Let $R=|Y|\cap\Reg(X)$. Since $|Y|$ is a finite union of closed simplices, it is closed in $|X|$, and hence $R$ is closed in $\Reg(X)$. To show that $R$ is open in $\Reg(X)$, take $p\in R$ and let $\sigma$ be the simplex of $Y$ whose interior contains $p$. By Fact~\ref{fact:local}\textup{(i)}, we distinguish three cases. If $\sigma$ is a triangle, its interior is an open neighbourhood of $p$ contained in $|Y|$. If $\sigma$ is an edge, it has degree two in $X$, and both incident triangles belong to $Y$ since $Y$ is a core. If $\sigma$ is a vertex $x$, then $L_X(x)$ is a cycle. Since $Y$ is a core, its link $L_Y(x)$ is a nonempty subgraph of $L_X(x)$ with minimum degree at least two, so $L_Y(x)=L_X(x)$. In each case, every simplex of $X$ containing $\sigma$ belongs to $Y$, and hence $p$ has a neighbourhood in $|X|$ contained in $|Y|$. Thus $R$ is open in $\Reg(X)$.

By Fact~\ref{fact:local}\textup{(i)}, the interiors of the triangles of $Y$ lie in $R$. Since $Y$ is pure, the union of these interiors is dense in $|Y|$. Since $R\subseteq |Y|$ and $|Y|$ is closed in $|X|$, we have $\overline{R}=|Y|$, where the closure is taken in $|X|$. The homeomorphism $h$ maps $\Reg(X)$ onto $\Reg(T)$, so $h(R)$ is both open and closed in $\Reg(T)$. For every triangle of $T$, its interior is a connected subset of $\Reg(T)$, and its intersection with $h(R)$ is both open and closed in that interior. By connectedness, each triangle interior of $T$ is either contained in $h(R)$ or disjoint from it. Let $S$ be the subcomplex of $T$ generated by all triangles whose interiors are contained in $h(R)$, that is,
\[
F(S)=\{\sigma\in F(T):\operatorname{relint}|\sigma|\subseteq h(R)\}.
\]
By Fact~\ref{fact:local}\textup{(i)}, the union of the interiors of the triangles of $T$ is dense in $\Reg(T)$. Since $h(R)$ is open in $\Reg(T)$, the union of the interiors of the triangles of $S$ is dense in $h(R)$. As $S$ is finite, we have
\[
|S|=\bigcup_{\sigma\in F(S)}|\sigma|=\overline{\bigcup_{\sigma\in F(S)}\operatorname{relint}|\sigma|}=\overline{h(R)}=h(\overline{R})=h(|Y|),
\]
where the closures are taken in the respective ambient spaces. Since $Y$ is a core and $|S|\cong|Y|$, Fact~\ref{fact:local} implies that $S$ is also a core. Consequently, every complex containing a homeomorphic copy of $X$ also contains a homeomorphic copy of $Y$, giving $\exhom(n,Y)\le\exhom(n,X)$.
\end{proof}

The next lemma gives a lower bound on the number of triangles in a triangulation of a minimal core. Its proof adapts the deletion and collapse argument of Costa, Farber and Horak~\cite[proof of Lemma~5.6]{CFH}.

\begin{lemma}\label{lem:minimal}
Let $Y$ be a minimal core. Every triangulation $T$ of $|Y|$ satisfies $f(T)\ge 2v(T)-4$.
\end{lemma}

\begin{proof}
Since each connected component of $Y$ is a core, $Y$ is connected. Delete a triangle from $Y$ while retaining its boundary. The resulting complex is connected since its vertices and edges are unchanged, and contains no core by the minimality of $Y$. By Fact~\ref{fact:collapse}, it collapses to a connected graph $G$ with the same Euler characteristic. Since $G$ is connected, we have $\chi(G)=v(G)-e(G)\le1$. Hence $\chi(Y)=1+\chi(G)\le2$.

For every finite $2$-complex $T$, counting edge--triangle incidences gives $\sum_{a\in E(T)}d_T(a)=3f(T)$. Combining this identity with Euler's formula, we obtain
\begin{equation*}\label{eq:faceidentity}
f(T)=2v(T)-2\chi(T)+\sum_{a\in E(T)}(d_T(a)-2).
\end{equation*}
Since $|T|\cong|Y|$, Fact~\ref{fact:local} implies that $T$ is a core. Thus $d_T(a)\ge 2$ for every $a\in E(T)$. Since $\chi(T)=\chi(Y)\le 2$, the above identity gives $f(T)\ge 2v(T)-4$.
\end{proof}

Combining the preceding two lemmas with Theorem~\ref{thm:count}, we obtain the desired lower bound.

\begin{proof}[Proof of the lower bound in Theorem~\ref{thm:main}]
Suppose that $X$ contains a core, and choose a minimal core $Y\subseteq X$. By Lemma~\ref{lem:persistence}, $\exhom(n,X)\ge\exhom(n,Y)$.

Let $A_Y$ be the constant from Theorem~\ref{thm:count}, and set $c=(2A_Y)^{-1}$ and $p=cn^{-1/2}$. Starting with the complete graph on $[n]$, form a random simplicial complex $H$ by adding each triangle independently with probability $p$. Let $M$ and $N$ denote the number of triangles and the number of homeomorphic copies of $Y$ in $H$, respectively.

For each triangulation $T$ of $|Y|$, there are at most $n^{v(T)}$ copies of $T$ on $[n]$, each of which is contained in $H$ with probability $p^{f(T)}$. By Lemma~\ref{lem:minimal}, the expected number of copies of $T$ in $H$ is at most
\[
n^{v(T)}p^{f(T)}=c^{f(T)}n^{v(T)-f(T)/2}\le c^{f(T)}n^2.
\]
Summing over all triangulations of $|Y|$ up to simplicial isomorphism and applying Theorem~\ref{thm:count}, we obtain
\begin{equation}\label{eq:copies}
\mathbb E N\le n^2\sum_{f\ge1}a_Y(f)c^f\le n^2\sum_{f\ge1}(A_Yc)^f=n^2.
\end{equation}

On the other hand, $\mathbb E M=p\binom n3$. Hence there exists a choice of $H$ for which
\[
M-N\ge\mathbb E(M-N)\ge cn^{-1/2}\binom n3-n^2=\left(\frac c6-o(1)\right)n^{5/2}.
\]
Deleting one triangle from each homeomorphic copy of $Y$ in $H$ yields a simplicial complex with at least $M-N$ triangles and no homeomorphic copy of $Y$. Consequently, $\exhom(n,X)\ge\exhom(n,Y)\ge(c/12)n^{5/2}$ for all sufficiently large $n$, as desired.
\end{proof}

\section{Counting triangulations}\label{sec:enumeration}

Fix a finite pure $2$-complex $X$. To prove Theorem~\ref{thm:count}, we cut each triangulation $T$ of $|X|$ into triangular maps on compact connected surfaces. Related decompositions were studied by Whittlesey~\cite{Whittlesey} and by Shawe-Taylor and Pisanski~\cite[Section~3]{SP}. We show that the homeomorphism types of these surfaces, counted with multiplicity, depend only on $|X|$. We can therefore apply Gao's enumeration theorem~\cite{Gao} to a fixed collection of surfaces.

The main difficulty is to count the ways to recover $T$ from these maps. Subdividing an edge of degree at least three can make the number of edge identifications arbitrarily large without changing $|X|$. We show that it suffices to mark a bounded number of vertices on the surfaces. Once we specify which paths between consecutive boundary marks to glue together and in which directions, the correspondence between their edges is forced. Thus a fixed tuple of maps with $f$ faces in total gives rise to only polynomially many triangulations of $|X|$.

\subsection{Counting triangular maps on a surface}\label{subsec:surface-count}

For a compact connected surface $S$, let $m_S(f)$ denote the number of triangular maps on $S$ with $f$ faces, counted up to equivalence. A triangular map on a closed surface is \emph{rooted} by choosing an edge and specifying a direction along it and a local side of the edge. We use the following consequence of Gao's asymptotic formula.

\begin{lemma}[Gao~{\cite[Theorem~1]{Gao}}]\label{lem:gao}
For every closed connected surface $S$, there is a constant $A_S>1$ such that the number of rooted triangular maps on $S$ with $v$ vertices is at most $A_S^v$ for every $v\ge1$.
\end{lemma}

\begin{lemma}\label{lem:surfacecount}
For every compact connected surface $S$, there is a constant $C_S>1$ such that $m_S(f)\le C_S^f$ for every $f\ge1$.
\end{lemma}

\begin{proof}
Let $b$ be the number of boundary components of $S$, and let $\widehat S$ be the closed surface obtained by capping each of them with a disk. Given a triangular map on $S$ with $f$ faces, cone each boundary cycle to a new vertex in the corresponding disk (Figure~\ref{fig:operations}). This also works for boundary cycles of length one or two, since triangular maps allow loops and multiple edges. Deleting the $b$ new vertices and their incident edges and faces recovers the original map.

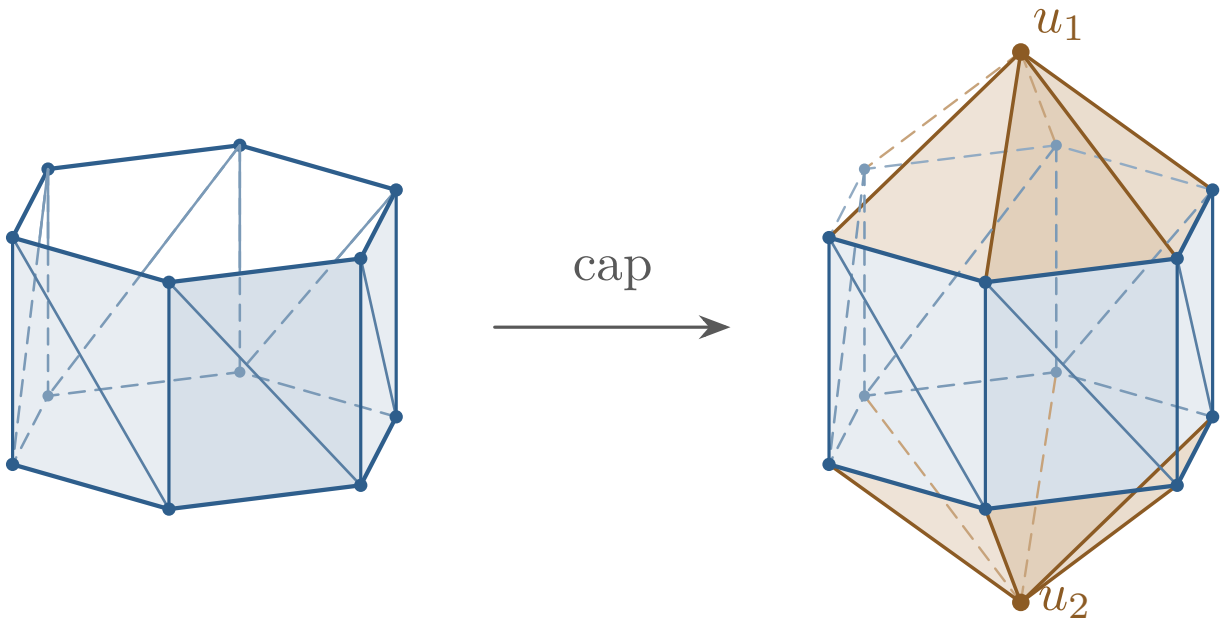
\begin{figure}[htbp]
\centering
\begin{tikzpicture}[font=\small,line cap=round,line join=round]
\foreach \panel/\xshift in {0/0,1/5.4}{
  \begin{scope}[shift={(\xshift,0)}]
  \foreach \i/\angle in {1/-160,2/-100,3/-40,4/20,5/80,6/140}{
    \coordinate (t\i) at ({1.35*cos(\angle)},{.75+.46*sin(\angle)});
    \coordinate (b\i) at ({1.35*cos(\angle)},{-.75+.46*sin(\angle)});
  }
  \coordinate (u1) at (0,1.82);
  \coordinate (u2) at (0,-1.82);
  \foreach \i/\j/\tone in {1/2/11,2/3/19,3/4/11}{
    \fill[branchblue!\tone] (t\i)--(t\j)--(b\j)--(b\i)--cycle;
  }
  \ifnum\panel=1\relax
    \foreach \i/\j/\tone in {1/2/19,2/3/32,3/4/23}{
      \fill[branchochre!\tone] (u1)--(t\i)--(t\j)--cycle;
      \fill[branchochre!\tone] (u2)--(b\i)--(b\j)--cycle;
    }
    \draw[branchblue!52,densely dashed,line width=.45pt] (t4)--(t5)--(t6)--(t1);
    \foreach \i in {5,6}{
      \draw[branchochre!62,densely dashed,line width=.45pt] (u1)--(t\i) (u2)--(b\i);
    }
    \foreach \i in {1,2,3,4}{
      \draw[branchochre!85!black,line width=.65pt] (u1)--(t\i) (u2)--(b\i);
    }
    \fill[branchochre!85!black] (u1) circle (1.65pt) node[above right,inner sep=2pt] {$u_1$};
    \fill[branchochre!85!black] (u2) circle (1.65pt) node[right=2pt,inner sep=1pt] {$u_2$};
  \else
    \draw[branchblue,line width=.8pt] (t4)--(t5)--(t6)--(t1);
    \foreach \i in {5,6}{\fill[branchblue] (t\i) circle (1.25pt);}
  \fi
  \draw[branchblue!63,densely dashed,line width=.48pt] (b4)--(b5)--(b6)--(b1);
  \foreach \i/\j in {4/5,5/6,6/1}{
    \draw[branchblue!63,densely dashed,line width=.48pt] (t\i)--(b\j);
  }
  \foreach \i in {5,6}{
    \draw[branchblue!63,densely dashed,line width=.48pt] (t\i)--(b\i);
    \fill[branchblue!63] (b\i) circle (1.05pt);
    \ifnum\panel=1\relax
      \fill[branchblue!63] (t\i) circle (1.05pt);
    \fi
  }
  \ifnum\panel=0\relax
    \begin{scope}
    \clip (t1)--(t2)--(t3)--(t4)--(t5)--(t6)--cycle;
    \foreach \i/\j in {4/5,5/6,6/1}{
      \draw[branchblue!63,line width=.48pt] (t\i)--(b\j);
    }
    \foreach \i in {5,6}{
      \draw[branchblue!63,line width=.48pt] (t\i)--(b\i);
    }
    \end{scope}
  \fi
  \foreach \i/\j in {1/2,2/3,3/4}{
    \draw[branchblue!80,line width=.5pt] (t\i)--(b\j);
  }
  \foreach \i in {1,2,3,4}{
    \draw[branchblue,line width=.6pt] (t\i)--(b\i);
  }
  \draw[branchblue,line width=.8pt] (t1)--(t2)--(t3)--(t4) (b1)--(b2)--(b3)--(b4);
  \foreach \i in {1,2,3,4}{
    \fill[branchblue] (t\i) circle (1.25pt) (b\i) circle (1.25pt);
  }
  \ifnum\panel=0\relax
    \node at (0,-2.29) {(a) A triangulated cylinder $S$};
  \else
    \node at (0,-2.29) {(b) The capped surface $\widehat S$};
  \fi
  \end{scope}
}
\draw[-{Stealth[length=2.1mm]},black!65,line width=.6pt] (1.92,0)--(3.48,0)
  node[midway,above=3pt] {cap};
\end{tikzpicture}
\caption{Capping the two boundary cycles of $S$ by coning them to $u_1$ and $u_2$, respectively. The resulting surface $\widehat S$ is a sphere.}
\label{fig:operations}
\end{figure}

The original map has at most $3f$ vertices, so the capped map has at most $3f+b$ vertices. Every capped map admits a root, and we can specify the new vertices in at most $(3f+b)^b$ ways. Thus Lemma~\ref{lem:gao} gives
\[
m_S(f)\le (3f+b)^b\sum_{v=1}^{3f+b} A_{\widehat S}^v\le C_S^f
\]
for some $C_S>1$, since $b$ and $\widehat S$ are fixed. This includes the case $b=0$.
\end{proof}

\subsection{Decomposing a triangulation into surfaces}\label{subsec:surface-decomposition}

Let $T$ be a triangulation of $|X|$. By Fact~\ref{fact:local}\textup{(ii)}, $T$ is pure. Take a separate copy of each triangle of $T$. For every edge of degree two, glue its two copies together, matching the original endpoints. Leave the copies of all other edges unglued. Identify vertices only as required by these gluings. Denote the resulting decomposition into vertices, edges and triangular faces by $M_T$. Sending each triangle copy back to its original triangle defines a continuous finite-to-one map $\nu_T:|M_T|\to |T|$. Since $T$ is pure, $\nu_T$ is surjective. Put $R_T=\nu_T^{-1}(\Reg(T))$.

\begin{figure}[!htbp]
\centering
\begin{tikzpicture}[x=.95cm,y=.95cm,line cap=round,line join=round,font=\small]
\node at (1.85,2.65) {A three-page neighbourhood};
\node at (8.9,2.65) {Separated pages};
\shade[top color=branchgreen!9,bottom color=branchgreen!35,draw=branchgreen!75,line width=.55pt] (1.7960,-1.3600) -- (1.8541,-1.3003) -- (1.9126,-1.2370) -- (1.9714,-1.1704) -- (2.0302,-1.1005) -- (2.0889,-1.0277) -- (2.1474,-0.9520) -- (2.2055,-0.8737) -- (2.2631,-0.7930) -- (2.3199,-0.7101) -- (2.3758,-0.6253) -- (2.4307,-0.5388) -- (2.4845,-0.4508) -- (2.5369,-0.3615) -- (2.5878,-0.2713) -- (2.6371,-0.1803) -- (2.6847,-0.0888) -- (2.7304,0.0029) -- (2.7741,0.0946) -- (2.8156,0.1860) -- (2.8550,0.2770) -- (2.8919,0.3671) -- (2.9265,0.4563) -- (2.9585,0.5442) -- (2.9879,0.6307) -- (3.0145,0.7154) -- (3.0384,0.7981) -- (3.0595,0.8786) -- (3.0776,0.9568) -- (3.0928,1.0323) -- (3.1050,1.1050) -- (3.1142,1.1747) -- (3.1203,1.2411) -- (3.1233,1.3041) -- (3.1233,1.3636) -- (3.1201,1.4193) -- (3.1140,1.4712) -- (3.1047,1.5190) -- (3.0924,1.5626) -- (3.0772,1.6020) -- (3.0590,1.6370) -- (3.0378,1.6674) -- (3.0139,1.6934) -- (2.9871,1.7146) -- (2.9577,1.7312) -- (2.9256,1.7430) -- (2.8910,1.7501) -- (2.8539,1.7523) -- (2.8145,1.7498) -- (2.7729,1.7424) -- (2.7292,1.7303) -- (2.6834,1.7134) -- (2.6358,1.6919) -- (2.5864,1.6657) -- (2.5355,1.6349) -- (2.4830,1.5997) -- (2.4293,1.5600) -- (2.3743,1.5161) -- (2.3184,1.4681) -- (2.2616,1.4160) -- (2.2040,1.3600) -- cycle;
\draw[branchgreen!35,line width=.35pt] (1.9225,-0.5168) -- (1.9594,-0.4782) -- (1.9966,-0.4360) -- (2.0338,-0.3905) -- (2.0708,-0.3420) -- (2.1072,-0.2909) -- (2.1428,-0.2376) -- (2.1773,-0.1825) -- (2.2105,-0.1260) -- (2.2421,-0.0685) -- (2.2718,-0.0105) -- (2.2995,0.0475) -- (2.3249,0.1052) -- (2.3478,0.1621) -- (2.3681,0.2178) -- (2.3855,0.2718) -- (2.4001,0.3238) -- (2.4115,0.3733) -- (2.4199,0.4199) -- (2.4251,0.4633) -- (2.4270,0.5033) -- (2.4257,0.5393) -- (2.4211,0.5713) -- (2.4133,0.5990) -- (2.4024,0.6220) -- (2.3884,0.6404) -- (2.3715,0.6539) -- (2.3517,0.6623) -- (2.3293,0.6658) -- (2.3043,0.6642) -- (2.2771,0.6575) -- (2.2477,0.6458) -- (2.2165,0.6292) -- (2.1836,0.6079) -- (2.1493,0.5819) -- (2.1138,0.5514) -- (2.0775,0.5168);
\draw[branchgreen!35,line width=.35pt] (1.8572,-0.9520) -- (1.9252,-0.8810) -- (1.9937,-0.8032) -- (2.0623,-0.7194) -- (2.1304,-0.6300) -- (2.1975,-0.5359) -- (2.2631,-0.4377) -- (2.3267,-0.3362) -- (2.3878,-0.2321) -- (2.4460,-0.1262) -- (2.5007,-0.0194) -- (2.5517,0.0876) -- (2.5985,0.1939) -- (2.6407,0.2987) -- (2.6780,0.4012) -- (2.7102,0.5007) -- (2.7370,0.5964) -- (2.7581,0.6876) -- (2.7735,0.7735) -- (2.7830,0.8535) -- (2.7865,0.9271) -- (2.7841,0.9935) -- (2.7757,1.0525) -- (2.7614,1.1034) -- (2.7413,1.1459) -- (2.7155,1.1797) -- (2.6843,1.2045) -- (2.6479,1.2201) -- (2.6066,1.2265) -- (2.5606,1.2235) -- (2.5104,1.2112) -- (2.4563,1.1897) -- (2.3987,1.1591) -- (2.3381,1.1198) -- (2.2749,1.0719) -- (2.2097,1.0158) -- (2.1428,0.9520);
\draw[branchgreen,line width=1.1pt] (1.7960,-1.3600) -- (1.8541,-1.3003) -- (1.9126,-1.2370) -- (1.9714,-1.1704) -- (2.0302,-1.1005) -- (2.0889,-1.0277) -- (2.1474,-0.9520) -- (2.2055,-0.8737) -- (2.2631,-0.7930) -- (2.3199,-0.7101) -- (2.3758,-0.6253) -- (2.4307,-0.5388) -- (2.4845,-0.4508) -- (2.5369,-0.3615) -- (2.5878,-0.2713) -- (2.6371,-0.1803) -- (2.6847,-0.0888) -- (2.7304,0.0029) -- (2.7741,0.0946) -- (2.8156,0.1860) -- (2.8550,0.2770) -- (2.8919,0.3671) -- (2.9265,0.4563) -- (2.9585,0.5442) -- (2.9879,0.6307) -- (3.0145,0.7154) -- (3.0384,0.7981) -- (3.0595,0.8786) -- (3.0776,0.9568) -- (3.0928,1.0323) -- (3.1050,1.1050) -- (3.1142,1.1747) -- (3.1203,1.2411) -- (3.1233,1.3041) -- (3.1233,1.3636) -- (3.1201,1.4193) -- (3.1140,1.4712) -- (3.1047,1.5190) -- (3.0924,1.5626) -- (3.0772,1.6020) -- (3.0590,1.6370) -- (3.0378,1.6674) -- (3.0139,1.6934) -- (2.9871,1.7146) -- (2.9577,1.7312) -- (2.9256,1.7430) -- (2.8910,1.7501) -- (2.8539,1.7523) -- (2.8145,1.7498) -- (2.7729,1.7424) -- (2.7292,1.7303) -- (2.6834,1.7134) -- (2.6358,1.6919) -- (2.5864,1.6657) -- (2.5355,1.6349) -- (2.4830,1.5997) -- (2.4293,1.5600) -- (2.3743,1.5161) -- (2.3184,1.4681) -- (2.2616,1.4160) -- (2.2040,1.3600);
\shade[top color=branchblue!9,bottom color=branchblue!35,draw=branchblue!75,line width=.55pt] (1.7960,-1.3600) -- (1.8429,-1.4217) -- (1.8902,-1.4796) -- (1.9378,-1.5333) -- (1.9856,-1.5829) -- (2.0334,-1.6281) -- (2.0811,-1.6689) -- (2.1286,-1.7051) -- (2.1758,-1.7366) -- (2.2224,-1.7634) -- (2.2685,-1.7853) -- (2.3138,-1.8023) -- (2.3583,-1.8144) -- (2.4017,-1.8215) -- (2.4441,-1.8237) -- (2.4853,-1.8208) -- (2.5251,-1.8129) -- (2.5635,-1.8001) -- (2.6004,-1.7824) -- (2.6356,-1.7597) -- (2.6690,-1.7322) -- (2.7006,-1.7000) -- (2.7304,-1.6631) -- (2.7581,-1.6217) -- (2.7837,-1.5758) -- (2.8072,-1.5256) -- (2.8284,-1.4712) -- (2.8474,-1.4128) -- (2.8641,-1.3505) -- (2.8784,-1.2845) -- (2.8903,-1.2150) -- (2.8998,-1.1422) -- (2.9067,-1.0662) -- (2.9112,-0.9873) -- (2.9133,-0.9057) -- (2.9128,-0.8216) -- (2.9098,-0.7353) -- (2.9043,-0.6469) -- (2.8963,-0.5568) -- (2.8859,-0.4652) -- (2.8730,-0.3722) -- (2.8578,-0.2783) -- (2.8402,-0.1836) -- (2.8203,-0.0884) -- (2.7981,0.0071) -- (2.7738,0.1025) -- (2.7473,0.1977) -- (2.7188,0.2923) -- (2.6883,0.3861) -- (2.6560,0.4789) -- (2.6218,0.5703) -- (2.5860,0.6602) -- (2.5485,0.7482) -- (2.5095,0.8342) -- (2.4691,0.9180) -- (2.4275,0.9992) -- (2.3846,1.0777) -- (2.3408,1.1532) -- (2.2959,1.2255) -- (2.2503,1.2945) -- (2.2040,1.3600) -- cycle;
\draw[branchblue!35,line width=.35pt] (1.9225,-0.5168) -- (1.9523,-0.5551) -- (1.9824,-0.5891) -- (2.0127,-0.6187) -- (2.0429,-0.6435) -- (2.0727,-0.6635) -- (2.1020,-0.6784) -- (2.1305,-0.6882) -- (2.1581,-0.6927) -- (2.1844,-0.6919) -- (2.2093,-0.6859) -- (2.2327,-0.6746) -- (2.2542,-0.6582) -- (2.2739,-0.6369) -- (2.2914,-0.6106) -- (2.3067,-0.5797) -- (2.3197,-0.5444) -- (2.3303,-0.5050) -- (2.3383,-0.4617) -- (2.3438,-0.4149) -- (2.3466,-0.3649) -- (2.3468,-0.3122) -- (2.3444,-0.2571) -- (2.3394,-0.2000) -- (2.3317,-0.1414) -- (2.3216,-0.0818) -- (2.3090,-0.0215) -- (2.2940,0.0390) -- (2.2768,0.0991) -- (2.2575,0.1585) -- (2.2363,0.2167) -- (2.2132,0.2733) -- (2.1886,0.3277) -- (2.1624,0.3797) -- (2.1351,0.4288) -- (2.1067,0.4746) -- (2.0775,0.5168);
\draw[branchblue!35,line width=.35pt] (1.8572,-0.9520) -- (1.9121,-1.0225) -- (1.9676,-1.0852) -- (2.0234,-1.1397) -- (2.0790,-1.1855) -- (2.1340,-1.2222) -- (2.1879,-1.2497) -- (2.2405,-1.2677) -- (2.2912,-1.2760) -- (2.3397,-1.2746) -- (2.3856,-1.2635) -- (2.4286,-1.2427) -- (2.4683,-1.2126) -- (2.5045,-1.1732) -- (2.5368,-1.1248) -- (2.5650,-1.0679) -- (2.5889,-1.0029) -- (2.6084,-0.9302) -- (2.6232,-0.8505) -- (2.6333,-0.7643) -- (2.6385,-0.6723) -- (2.6389,-0.5751) -- (2.6345,-0.4736) -- (2.6252,-0.3685) -- (2.6111,-0.2606) -- (2.5924,-0.1506) -- (2.5692,-0.0396) -- (2.5417,0.0718) -- (2.5100,0.1826) -- (2.4744,0.2920) -- (2.4353,0.3992) -- (2.3928,0.5034) -- (2.3473,0.6037) -- (2.2992,0.6994) -- (2.2488,0.7898) -- (2.1966,0.8743) -- (2.1428,0.9520);
\draw[branchblue,line width=1.1pt] (1.7960,-1.3600) -- (1.8429,-1.4217) -- (1.8902,-1.4796) -- (1.9378,-1.5333) -- (1.9856,-1.5829) -- (2.0334,-1.6281) -- (2.0811,-1.6689) -- (2.1286,-1.7051) -- (2.1758,-1.7366) -- (2.2224,-1.7634) -- (2.2685,-1.7853) -- (2.3138,-1.8023) -- (2.3583,-1.8144) -- (2.4017,-1.8215) -- (2.4441,-1.8237) -- (2.4853,-1.8208) -- (2.5251,-1.8129) -- (2.5635,-1.8001) -- (2.6004,-1.7824) -- (2.6356,-1.7597) -- (2.6690,-1.7322) -- (2.7006,-1.7000) -- (2.7304,-1.6631) -- (2.7581,-1.6217) -- (2.7837,-1.5758) -- (2.8072,-1.5256) -- (2.8284,-1.4712) -- (2.8474,-1.4128) -- (2.8641,-1.3505) -- (2.8784,-1.2845) -- (2.8903,-1.2150) -- (2.8998,-1.1422) -- (2.9067,-1.0662) -- (2.9112,-0.9873) -- (2.9133,-0.9057) -- (2.9128,-0.8216) -- (2.9098,-0.7353) -- (2.9043,-0.6469) -- (2.8963,-0.5568) -- (2.8859,-0.4652) -- (2.8730,-0.3722) -- (2.8578,-0.2783) -- (2.8402,-0.1836) -- (2.8203,-0.0884) -- (2.7981,0.0071) -- (2.7738,0.1025) -- (2.7473,0.1977) -- (2.7188,0.2923) -- (2.6883,0.3861) -- (2.6560,0.4789) -- (2.6218,0.5703) -- (2.5860,0.6602) -- (2.5485,0.7482) -- (2.5095,0.8342) -- (2.4691,0.9180) -- (2.4275,0.9992) -- (2.3846,1.0777) -- (2.3408,1.1532) -- (2.2959,1.2255) -- (2.2503,1.2945) -- (2.2040,1.3600);
\shade[top color=branchochre!9,bottom color=branchochre!35,draw=branchochre!75,line width=.55pt] (1.7960,-1.3600) -- (1.6919,-1.3524) -- (1.5886,-1.3411) -- (1.4864,-1.3260) -- (1.3856,-1.3074) -- (1.2865,-1.2852) -- (1.1894,-1.2594) -- (1.0945,-1.2302) -- (1.0021,-1.1977) -- (0.9124,-1.1618) -- (0.8257,-1.1228) -- (0.7422,-1.0807) -- (0.6622,-1.0356) -- (0.5858,-0.9877) -- (0.5133,-0.9371) -- (0.4449,-0.8839) -- (0.3807,-0.8283) -- (0.3210,-0.7704) -- (0.2659,-0.7104) -- (0.2155,-0.6484) -- (0.1700,-0.5847) -- (0.1296,-0.5194) -- (0.0942,-0.4527) -- (0.0641,-0.3847) -- (0.0393,-0.3156) -- (0.0199,-0.2457) -- (0.0059,-0.1752) -- (-0.0026,-0.1041) -- (-0.0057,-0.0328) -- (-0.0032,0.0387) -- (0.0047,0.1100) -- (0.0181,0.1810) -- (0.0370,0.2516) -- (0.0612,0.3214) -- (0.0907,0.3904) -- (0.1255,0.4583) -- (0.1654,0.5249) -- (0.2103,0.5901) -- (0.2602,0.6537) -- (0.3148,0.7154) -- (0.3740,0.7753) -- (0.4377,0.8330) -- (0.5057,0.8884) -- (0.5777,0.9414) -- (0.6537,0.9918) -- (0.7334,1.0395) -- (0.8165,1.0843) -- (0.9029,1.1261) -- (0.9922,1.1649) -- (1.0844,1.2005) -- (1.1790,1.2328) -- (1.2759,1.2617) -- (1.3748,1.2872) -- (1.4754,1.3091) -- (1.5774,1.3274) -- (1.6806,1.3421) -- (1.7847,1.3532) -- (1.8894,1.3605) -- (1.9943,1.3640) -- (2.0993,1.3639) -- (2.2040,1.3600) -- cycle;
\draw[branchochre!35,line width=.35pt] (1.9225,-0.5168) -- (1.8567,-0.5112) -- (1.7920,-0.5017) -- (1.7289,-0.4884) -- (1.6678,-0.4713) -- (1.6093,-0.4507) -- (1.5538,-0.4267) -- (1.5016,-0.3994) -- (1.4532,-0.3690) -- (1.4090,-0.3359) -- (1.3693,-0.3002) -- (1.3344,-0.2622) -- (1.3046,-0.2222) -- (1.2801,-0.1805) -- (1.2610,-0.1375) -- (1.2476,-0.0934) -- (1.2398,-0.0486) -- (1.2379,-0.0034) -- (1.2418,0.0418) -- (1.2514,0.0867) -- (1.2668,0.1309) -- (1.2877,0.1741) -- (1.3140,0.2160) -- (1.3456,0.2563) -- (1.3821,0.2946) -- (1.4234,0.3307) -- (1.4690,0.3642) -- (1.5187,0.3950) -- (1.5720,0.4228) -- (1.6286,0.4473) -- (1.6880,0.4685) -- (1.7498,0.4860) -- (1.8135,0.4999) -- (1.8786,0.5100) -- (1.9447,0.5162) -- (2.0111,0.5185) -- (2.0775,0.5168);
\draw[branchochre!35,line width=.35pt] (1.8572,-0.9520) -- (1.7360,-0.9417) -- (1.6168,-0.9242) -- (1.5006,-0.8996) -- (1.3881,-0.8682) -- (1.2803,-0.8303) -- (1.1780,-0.7860) -- (1.0819,-0.7357) -- (0.9928,-0.6798) -- (0.9114,-0.6187) -- (0.8383,-0.5529) -- (0.7740,-0.4830) -- (0.7190,-0.4093) -- (0.6738,-0.3325) -- (0.6387,-0.2532) -- (0.6139,-0.1720) -- (0.5997,-0.0895) -- (0.5962,-0.0063) -- (0.6033,0.0770) -- (0.6211,0.1597) -- (0.6493,0.2411) -- (0.6878,0.3208) -- (0.7364,0.3980) -- (0.7945,0.4721) -- (0.8618,0.5427) -- (0.9378,0.6091) -- (1.0218,0.6709) -- (1.1134,0.7276) -- (1.2116,0.7788) -- (1.3159,0.8240) -- (1.4253,0.8630) -- (1.5391,0.8953) -- (1.6565,0.9209) -- (1.7764,0.9395) -- (1.8981,0.9509) -- (2.0205,0.9551) -- (2.1428,0.9520);
\draw[branchochre,line width=1.1pt] (1.7960,-1.3600) -- (1.6919,-1.3524) -- (1.5886,-1.3411) -- (1.4864,-1.3260) -- (1.3856,-1.3074) -- (1.2865,-1.2852) -- (1.1894,-1.2594) -- (1.0945,-1.2302) -- (1.0021,-1.1977) -- (0.9124,-1.1618) -- (0.8257,-1.1228) -- (0.7422,-1.0807) -- (0.6622,-1.0356) -- (0.5858,-0.9877) -- (0.5133,-0.9371) -- (0.4449,-0.8839) -- (0.3807,-0.8283) -- (0.3210,-0.7704) -- (0.2659,-0.7104) -- (0.2155,-0.6484) -- (0.1700,-0.5847) -- (0.1296,-0.5194) -- (0.0942,-0.4527) -- (0.0641,-0.3847) -- (0.0393,-0.3156) -- (0.0199,-0.2457) -- (0.0059,-0.1752) -- (-0.0026,-0.1041) -- (-0.0057,-0.0328) -- (-0.0032,0.0387) -- (0.0047,0.1100) -- (0.0181,0.1810) -- (0.0370,0.2516) -- (0.0612,0.3214) -- (0.0907,0.3904) -- (0.1255,0.4583) -- (0.1654,0.5249) -- (0.2103,0.5901) -- (0.2602,0.6537) -- (0.3148,0.7154) -- (0.3740,0.7753) -- (0.4377,0.8330) -- (0.5057,0.8884) -- (0.5777,0.9414) -- (0.6537,0.9918) -- (0.7334,1.0395) -- (0.8165,1.0843) -- (0.9029,1.1261) -- (0.9922,1.1649) -- (1.0844,1.2005) -- (1.1790,1.2328) -- (1.2759,1.2617) -- (1.3748,1.2872) -- (1.4754,1.3091) -- (1.5774,1.3274) -- (1.6806,1.3421) -- (1.7847,1.3532) -- (1.8894,1.3605) -- (1.9943,1.3640) -- (2.0993,1.3639) -- (2.2040,1.3600);
\draw[black!85,line width=1.15pt] (1.796,-1.36)--(2.204,1.36);
\foreach \xx/\yy in {1.796/-1.36,2/0,2.204/1.36}
  \fill (\xx,\yy) circle[radius=2pt];
\node[below=3pt] at (1.796,-1.36) {$u$};
\node[above=3pt] at (2.204,1.36) {$v$};
\node[fill=white,inner sep=1pt,right=3pt] at (2,0) {$x$};
\draw[-{Stealth[length=2.3mm]},line width=.8pt] (4.2,0)--(6.2,0)
 node[midway,above=5pt,align=center] {separate\\the pages};
\shade[top color=branchgreen!9,bottom color=branchgreen!35,draw=branchgreen!75,line width=.55pt] (7.4908,0.5520) -- (7.5219,0.5840) -- (7.5532,0.6178) -- (7.5847,0.6535) -- (7.6162,0.6909) -- (7.6476,0.7299) -- (7.6789,0.7704) -- (7.7100,0.8123) -- (7.7408,0.8555) -- (7.7712,0.8999) -- (7.8012,0.9453) -- (7.8306,0.9916) -- (7.8593,1.0387) -- (7.8874,1.0865) -- (7.9146,1.1348) -- (7.9410,1.1835) -- (7.9665,1.2324) -- (7.9910,1.2815) -- (8.0143,1.3306) -- (8.0366,1.3796) -- (8.0577,1.4283) -- (8.0775,1.4765) -- (8.0959,1.5243) -- (8.1131,1.5713) -- (8.1288,1.6176) -- (8.1431,1.6629) -- (8.1559,1.7072) -- (8.1671,1.7503) -- (8.1768,1.7922) -- (8.1850,1.8326) -- (8.1915,1.8715) -- (8.1964,1.9088) -- (8.1997,1.9444) -- (8.2013,1.9781) -- (8.2013,2.0099) -- (8.1996,2.0398) -- (8.1963,2.0675) -- (8.1913,2.0931) -- (8.1848,2.1165) -- (8.1766,2.1375) -- (8.1669,2.1563) -- (8.1555,2.1726) -- (8.1427,2.1864) -- (8.1284,2.1978) -- (8.1126,2.2067) -- (8.0955,2.2130) -- (8.0769,2.2168) -- (8.0571,2.2180) -- (8.0360,2.2166) -- (8.0137,2.2127) -- (7.9903,2.2062) -- (7.9658,2.1972) -- (7.9403,2.1856) -- (7.9139,2.1716) -- (7.8866,2.1552) -- (7.8586,2.1363) -- (7.8298,2.1151) -- (7.8004,2.0916) -- (7.7704,2.0658) -- (7.7400,2.0380) -- (7.7092,2.0080) -- cycle;
\draw[branchgreen!35,line width=.35pt] (7.5585,1.0034) -- (7.5783,1.0240) -- (7.5982,1.0466) -- (7.6181,1.0710) -- (7.6379,1.0969) -- (7.6574,1.1243) -- (7.6764,1.1528) -- (7.6949,1.1823) -- (7.7127,1.2126) -- (7.7296,1.2433) -- (7.7455,1.2744) -- (7.7603,1.3054) -- (7.7739,1.3363) -- (7.7862,1.3668) -- (7.7970,1.3966) -- (7.8064,1.4255) -- (7.8141,1.4533) -- (7.8203,1.4798) -- (7.8248,1.5048) -- (7.8275,1.5280) -- (7.8286,1.5494) -- (7.8279,1.5687) -- (7.8254,1.5858) -- (7.8212,1.6006) -- (7.8154,1.6130) -- (7.8079,1.6228) -- (7.7989,1.6300) -- (7.7883,1.6346) -- (7.7763,1.6364) -- (7.7629,1.6355) -- (7.7483,1.6320) -- (7.7326,1.6257) -- (7.7159,1.6168) -- (7.6983,1.6054) -- (7.6799,1.5915) -- (7.6609,1.5752) -- (7.6415,1.5566);
\draw[branchgreen!35,line width=.35pt] (7.5236,0.7704) -- (7.5599,0.8084) -- (7.5966,0.8500) -- (7.6333,0.8949) -- (7.6698,0.9427) -- (7.7057,0.9931) -- (7.7408,1.0457) -- (7.7749,1.1000) -- (7.8076,1.1558) -- (7.8387,1.2124) -- (7.8680,1.2696) -- (7.8953,1.3269) -- (7.9204,1.3838) -- (7.9430,1.4399) -- (7.9629,1.4948) -- (7.9802,1.5480) -- (7.9945,1.5993) -- (8.0058,1.6481) -- (8.0140,1.6941) -- (8.0191,1.7369) -- (8.0210,1.7763) -- (8.0197,1.8118) -- (8.0152,1.8434) -- (8.0076,1.8706) -- (7.9968,1.8934) -- (7.9830,1.9115) -- (7.9663,1.9247) -- (7.9468,1.9331) -- (7.9247,1.9365) -- (7.9001,1.9349) -- (7.8732,1.9284) -- (7.8443,1.9168) -- (7.8134,1.9005) -- (7.7810,1.8794) -- (7.7472,1.8538) -- (7.7122,1.8237) -- (7.6764,1.7896);
\draw[branchgreen,line width=1.1pt] (7.4908,0.5520) -- (7.5219,0.5840) -- (7.5532,0.6178) -- (7.5847,0.6535) -- (7.6162,0.6909) -- (7.6476,0.7299) -- (7.6789,0.7704) -- (7.7100,0.8123) -- (7.7408,0.8555) -- (7.7712,0.8999) -- (7.8012,0.9453) -- (7.8306,0.9916) -- (7.8593,1.0387) -- (7.8874,1.0865) -- (7.9146,1.1348) -- (7.9410,1.1835) -- (7.9665,1.2324) -- (7.9910,1.2815) -- (8.0143,1.3306) -- (8.0366,1.3796) -- (8.0577,1.4283) -- (8.0775,1.4765) -- (8.0959,1.5243) -- (8.1131,1.5713) -- (8.1288,1.6176) -- (8.1431,1.6629) -- (8.1559,1.7072) -- (8.1671,1.7503) -- (8.1768,1.7922) -- (8.1850,1.8326) -- (8.1915,1.8715) -- (8.1964,1.9088) -- (8.1997,1.9444) -- (8.2013,1.9781) -- (8.2013,2.0099) -- (8.1996,2.0398) -- (8.1963,2.0675) -- (8.1913,2.0931) -- (8.1848,2.1165) -- (8.1766,2.1375) -- (8.1669,2.1563) -- (8.1555,2.1726) -- (8.1427,2.1864) -- (8.1284,2.1978) -- (8.1126,2.2067) -- (8.0955,2.2130) -- (8.0769,2.2168) -- (8.0571,2.2180) -- (8.0360,2.2166) -- (8.0137,2.2127) -- (7.9903,2.2062) -- (7.9658,2.1972) -- (7.9403,2.1856) -- (7.9139,2.1716) -- (7.8866,2.1552) -- (7.8586,2.1363) -- (7.8298,2.1151) -- (7.8004,2.0916) -- (7.7704,2.0658) -- (7.7400,2.0380) -- (7.7092,2.0080);
\draw[black!65,line width=.8pt] (7.4908,0.5520) -- (7.7092,2.0080);
\fill (7.6000,1.2800) circle[radius=1.8pt];
\node[fill=white,inner sep=1pt,anchor=east] at (7.5100,1.2800) {$x_2$};
\shade[top color=branchblue!9,bottom color=branchblue!35,draw=branchblue!75,line width=.55pt] (10.2908,-0.7280) -- (10.3159,-0.7610) -- (10.3412,-0.7920) -- (10.3667,-0.8208) -- (10.3923,-0.8473) -- (10.4179,-0.8715) -- (10.4434,-0.8933) -- (10.4688,-0.9127) -- (10.4941,-0.9296) -- (10.5191,-0.9439) -- (10.5437,-0.9557) -- (10.5680,-0.9648) -- (10.5918,-0.9713) -- (10.6151,-0.9751) -- (10.6377,-0.9762) -- (10.6598,-0.9747) -- (10.6811,-0.9705) -- (10.7016,-0.9636) -- (10.7214,-0.9541) -- (10.7402,-0.9420) -- (10.7581,-0.9273) -- (10.7751,-0.9100) -- (10.7910,-0.8903) -- (10.8058,-0.8681) -- (10.8195,-0.8435) -- (10.8321,-0.8166) -- (10.8435,-0.7875) -- (10.8536,-0.7563) -- (10.8625,-0.7229) -- (10.8702,-0.6876) -- (10.8766,-0.6504) -- (10.8816,-0.6114) -- (10.8854,-0.5707) -- (10.8878,-0.5285) -- (10.8889,-0.4848) -- (10.8886,-0.4398) -- (10.8870,-0.3936) -- (10.8841,-0.3463) -- (10.8798,-0.2981) -- (10.8742,-0.2490) -- (10.8673,-0.1993) -- (10.8592,-0.1490) -- (10.8497,-0.0983) -- (10.8391,-0.0473) -- (10.8272,0.0038) -- (10.8142,0.0549) -- (10.8000,0.1058) -- (10.7848,0.1565) -- (10.7685,0.2067) -- (10.7511,0.2563) -- (10.7329,0.3053) -- (10.7137,0.3534) -- (10.6936,0.4005) -- (10.6727,0.4466) -- (10.6511,0.4914) -- (10.6288,0.5349) -- (10.6059,0.5769) -- (10.5824,0.6173) -- (10.5584,0.6560) -- (10.5340,0.6930) -- (10.5092,0.7280) -- cycle;
\draw[branchblue!35,line width=.35pt] (10.3585,-0.2766) -- (10.3744,-0.2971) -- (10.3906,-0.3154) -- (10.4068,-0.3312) -- (10.4229,-0.3445) -- (10.4389,-0.3552) -- (10.4546,-0.3632) -- (10.4699,-0.3684) -- (10.4846,-0.3708) -- (10.4987,-0.3704) -- (10.5121,-0.3671) -- (10.5245,-0.3611) -- (10.5361,-0.3524) -- (10.5466,-0.3409) -- (10.5560,-0.3269) -- (10.5642,-0.3103) -- (10.5711,-0.2914) -- (10.5768,-0.2703) -- (10.5811,-0.2471) -- (10.5840,-0.2221) -- (10.5856,-0.1954) -- (10.5857,-0.1671) -- (10.5844,-0.1376) -- (10.5817,-0.1071) -- (10.5776,-0.0757) -- (10.5721,-0.0438) -- (10.5654,-0.0115) -- (10.5574,0.0209) -- (10.5482,0.0531) -- (10.5379,0.0849) -- (10.5265,0.1160) -- (10.5141,0.1463) -- (10.5009,0.1754) -- (10.4870,0.2032) -- (10.4723,0.2295) -- (10.4571,0.2540) -- (10.4415,0.2766);
\draw[branchblue!35,line width=.35pt] (10.3236,-0.5096) -- (10.3529,-0.5473) -- (10.3827,-0.5809) -- (10.4125,-0.6101) -- (10.4423,-0.6346) -- (10.4717,-0.6543) -- (10.5006,-0.6690) -- (10.5287,-0.6786) -- (10.5559,-0.6830) -- (10.5818,-0.6823) -- (10.6064,-0.6763) -- (10.6294,-0.6652) -- (10.6507,-0.6491) -- (10.6700,-0.6280) -- (10.6873,-0.6021) -- (10.7024,-0.5717) -- (10.7153,-0.5368) -- (10.7257,-0.4980) -- (10.7336,-0.4553) -- (10.7390,-0.4091) -- (10.7418,-0.3599) -- (10.7420,-0.3079) -- (10.7396,-0.2535) -- (10.7346,-0.1972) -- (10.7271,-0.1395) -- (10.7171,-0.0806) -- (10.7047,-0.0212) -- (10.6899,0.0384) -- (10.6730,0.0977) -- (10.6540,0.1563) -- (10.6330,0.2137) -- (10.6103,0.2694) -- (10.5859,0.3232) -- (10.5602,0.3744) -- (10.5332,0.4228) -- (10.5052,0.4680) -- (10.4764,0.5096);
\draw[branchblue,line width=1.1pt] (10.2908,-0.7280) -- (10.3159,-0.7610) -- (10.3412,-0.7920) -- (10.3667,-0.8208) -- (10.3923,-0.8473) -- (10.4179,-0.8715) -- (10.4434,-0.8933) -- (10.4688,-0.9127) -- (10.4941,-0.9296) -- (10.5191,-0.9439) -- (10.5437,-0.9557) -- (10.5680,-0.9648) -- (10.5918,-0.9713) -- (10.6151,-0.9751) -- (10.6377,-0.9762) -- (10.6598,-0.9747) -- (10.6811,-0.9705) -- (10.7016,-0.9636) -- (10.7214,-0.9541) -- (10.7402,-0.9420) -- (10.7581,-0.9273) -- (10.7751,-0.9100) -- (10.7910,-0.8903) -- (10.8058,-0.8681) -- (10.8195,-0.8435) -- (10.8321,-0.8166) -- (10.8435,-0.7875) -- (10.8536,-0.7563) -- (10.8625,-0.7229) -- (10.8702,-0.6876) -- (10.8766,-0.6504) -- (10.8816,-0.6114) -- (10.8854,-0.5707) -- (10.8878,-0.5285) -- (10.8889,-0.4848) -- (10.8886,-0.4398) -- (10.8870,-0.3936) -- (10.8841,-0.3463) -- (10.8798,-0.2981) -- (10.8742,-0.2490) -- (10.8673,-0.1993) -- (10.8592,-0.1490) -- (10.8497,-0.0983) -- (10.8391,-0.0473) -- (10.8272,0.0038) -- (10.8142,0.0549) -- (10.8000,0.1058) -- (10.7848,0.1565) -- (10.7685,0.2067) -- (10.7511,0.2563) -- (10.7329,0.3053) -- (10.7137,0.3534) -- (10.6936,0.4005) -- (10.6727,0.4466) -- (10.6511,0.4914) -- (10.6288,0.5349) -- (10.6059,0.5769) -- (10.5824,0.6173) -- (10.5584,0.6560) -- (10.5340,0.6930) -- (10.5092,0.7280);
\draw[black!65,line width=.8pt] (10.2908,-0.7280) -- (10.5092,0.7280);
\fill (10.4000,0.0000) circle[radius=1.8pt];
\node[fill=white,inner sep=1pt,anchor=east] at (10.3100,0.0000) {$x_1$};
\shade[top color=branchochre!9,bottom color=branchochre!35,draw=branchochre!75,line width=.55pt] (8.1908,-2.0280) -- (8.1351,-2.0239) -- (8.0798,-2.0179) -- (8.0251,-2.0098) -- (7.9711,-1.9998) -- (7.9181,-1.9880) -- (7.8661,-1.9742) -- (7.8153,-1.9585) -- (7.7658,-1.9411) -- (7.7178,-1.9219) -- (7.6714,-1.9010) -- (7.6267,-1.8785) -- (7.5839,-1.8544) -- (7.5430,-1.8287) -- (7.5042,-1.8016) -- (7.4675,-1.7731) -- (7.4332,-1.7434) -- (7.4012,-1.7124) -- (7.3717,-1.6803) -- (7.3448,-1.6471) -- (7.3204,-1.6130) -- (7.2988,-1.5780) -- (7.2799,-1.5423) -- (7.2637,-1.5059) -- (7.2505,-1.4690) -- (7.2401,-1.4315) -- (7.2326,-1.3938) -- (7.2280,-1.3557) -- (7.2264,-1.3175) -- (7.2277,-1.2793) -- (7.2319,-1.2411) -- (7.2391,-1.2031) -- (7.2492,-1.1653) -- (7.2622,-1.1280) -- (7.2780,-1.0910) -- (7.2966,-1.0547) -- (7.3179,-1.0190) -- (7.3420,-0.9841) -- (7.3687,-0.9501) -- (7.3979,-0.9170) -- (7.4296,-0.8850) -- (7.4637,-0.8541) -- (7.5001,-0.8245) -- (7.5387,-0.7961) -- (7.5793,-0.7691) -- (7.6220,-0.7436) -- (7.6665,-0.7196) -- (7.7127,-0.6972) -- (7.7605,-0.6764) -- (7.8099,-0.6574) -- (7.8605,-0.6401) -- (7.9124,-0.6246) -- (7.9653,-0.6110) -- (8.0192,-0.5993) -- (8.0738,-0.5894) -- (8.1290,-0.5816) -- (8.1847,-0.5757) -- (8.2408,-0.5718) -- (8.2970,-0.5698) -- (8.3532,-0.5699) -- (8.4092,-0.5720) -- cycle;
\draw[branchochre!35,line width=.35pt] (8.2585,-1.5766) -- (8.2233,-1.5736) -- (8.1887,-1.5686) -- (8.1549,-1.5614) -- (8.1222,-1.5523) -- (8.0909,-1.5413) -- (8.0611,-1.5284) -- (8.0332,-1.5138) -- (8.0073,-1.4975) -- (7.9837,-1.4798) -- (7.9624,-1.4607) -- (7.9437,-1.4403) -- (7.9278,-1.4189) -- (7.9146,-1.3966) -- (7.9044,-1.3736) -- (7.8972,-1.3500) -- (7.8931,-1.3260) -- (7.8921,-1.3018) -- (7.8941,-1.2776) -- (7.8993,-1.2536) -- (7.9075,-1.2299) -- (7.9187,-1.2068) -- (7.9328,-1.1844) -- (7.9497,-1.1628) -- (7.9693,-1.1423) -- (7.9913,-1.1230) -- (8.0158,-1.1050) -- (8.0424,-1.0886) -- (8.0709,-1.0737) -- (8.1012,-1.0606) -- (8.1330,-1.0492) -- (8.1661,-1.0398) -- (8.2002,-1.0324) -- (8.2350,-1.0270) -- (8.2704,-1.0237) -- (8.3060,-1.0225) -- (8.3415,-1.0234);
\draw[branchochre!35,line width=.35pt] (8.2236,-1.8096) -- (8.1587,-1.8041) -- (8.0949,-1.7947) -- (8.0327,-1.7816) -- (7.9725,-1.7648) -- (7.9148,-1.7444) -- (7.8600,-1.7207) -- (7.8085,-1.6938) -- (7.7609,-1.6639) -- (7.7173,-1.6312) -- (7.6781,-1.5960) -- (7.6437,-1.5585) -- (7.6143,-1.5191) -- (7.5901,-1.4780) -- (7.5713,-1.4356) -- (7.5580,-1.3921) -- (7.5504,-1.3479) -- (7.5485,-1.3034) -- (7.5523,-1.2588) -- (7.5619,-1.2145) -- (7.5770,-1.1709) -- (7.5976,-1.1283) -- (7.6236,-1.0870) -- (7.6547,-1.0473) -- (7.6907,-1.0095) -- (7.7314,-0.9739) -- (7.7764,-0.9409) -- (7.8254,-0.9105) -- (7.8780,-0.8831) -- (7.9338,-0.8589) -- (7.9924,-0.8381) -- (8.0533,-0.8207) -- (8.1161,-0.8070) -- (8.1803,-0.7971) -- (8.2455,-0.7910) -- (8.3110,-0.7887) -- (8.3764,-0.7904);
\draw[branchochre,line width=1.1pt] (8.1908,-2.0280) -- (8.1351,-2.0239) -- (8.0798,-2.0179) -- (8.0251,-2.0098) -- (7.9711,-1.9998) -- (7.9181,-1.9880) -- (7.8661,-1.9742) -- (7.8153,-1.9585) -- (7.7658,-1.9411) -- (7.7178,-1.9219) -- (7.6714,-1.9010) -- (7.6267,-1.8785) -- (7.5839,-1.8544) -- (7.5430,-1.8287) -- (7.5042,-1.8016) -- (7.4675,-1.7731) -- (7.4332,-1.7434) -- (7.4012,-1.7124) -- (7.3717,-1.6803) -- (7.3448,-1.6471) -- (7.3204,-1.6130) -- (7.2988,-1.5780) -- (7.2799,-1.5423) -- (7.2637,-1.5059) -- (7.2505,-1.4690) -- (7.2401,-1.4315) -- (7.2326,-1.3938) -- (7.2280,-1.3557) -- (7.2264,-1.3175) -- (7.2277,-1.2793) -- (7.2319,-1.2411) -- (7.2391,-1.2031) -- (7.2492,-1.1653) -- (7.2622,-1.1280) -- (7.2780,-1.0910) -- (7.2966,-1.0547) -- (7.3179,-1.0190) -- (7.3420,-0.9841) -- (7.3687,-0.9501) -- (7.3979,-0.9170) -- (7.4296,-0.8850) -- (7.4637,-0.8541) -- (7.5001,-0.8245) -- (7.5387,-0.7961) -- (7.5793,-0.7691) -- (7.6220,-0.7436) -- (7.6665,-0.7196) -- (7.7127,-0.6972) -- (7.7605,-0.6764) -- (7.8099,-0.6574) -- (7.8605,-0.6401) -- (7.9124,-0.6246) -- (7.9653,-0.6110) -- (8.0192,-0.5993) -- (8.0738,-0.5894) -- (8.1290,-0.5816) -- (8.1847,-0.5757) -- (8.2408,-0.5718) -- (8.2970,-0.5698) -- (8.3532,-0.5699) -- (8.4092,-0.5720);
\draw[black!65,line width=.8pt] (8.1908,-2.0280) -- (8.4092,-0.5720);
\fill (8.3000,-1.3000) circle[radius=1.8pt];
\node[fill=white,inner sep=1pt,anchor=east] at (8.2100,-1.3000) {$x_3$};
\node[align=center] at (1.9,-2.55) {The coloured arcs form the link of $x$.};
\node at (8.8,-2.55) {$\nu_T^{-1}(x)=\{x_1,x_2,x_3\}$};
\end{tikzpicture}
\caption{At a vertex $x$ on the spine of a three-page book, splitting $u$ and $v$ in $L_T(x)$ gives three disjoint paths, the links of $x_1,x_2,x_3$.}
\label{fig:split-link}
\end{figure}
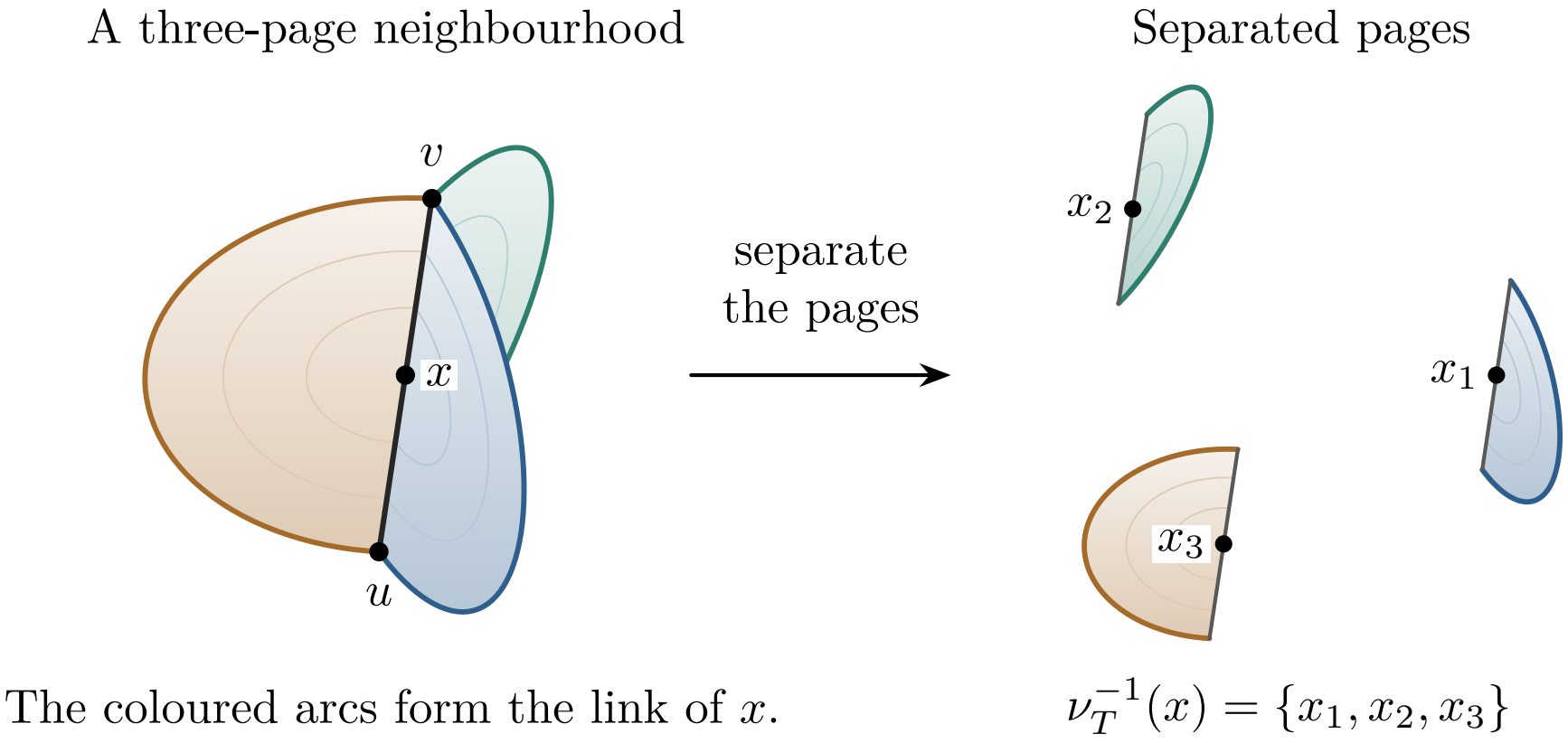

In the three-page book shown in Figure~\ref{fig:split-link}, the copies of the two spine edges $xu$ and $xv$ remain unglued, so $x$ splits into three vertices, one on each page.

\Needspace{11\baselineskip}

\begin{lemma}\label{lem:surface-decomposition}
For every triangulation $T$ of $|X|$, the following hold.
\begin{enumerate}
\item[\textup{(i)}] $M_T$ is a triangular map with $f(T)$ faces on the compact surface $|M_T|$.
\item[\textup{(ii)}] The restriction of $\nu_T$ to $R_T$ is a homeomorphism onto $\Reg(T)$.
\item[\textup{(iii)}] The set $R_T$ is obtained from the interior of $|M_T|$ by removing finitely many vertices. In particular, $R_T$ is dense in $|M_T|$, and every point of $|M_T|$ has a nested neighbourhood basis $(U_i)_{i\ge1}$ such that $U_i\cap R_T$ is connected for every $i$.
\end{enumerate}
\end{lemma}

\begin{proof}
\textup{(i)} Since $|M_T|$ is compact and every nonvertex point has a disk or half-disk neighbourhood, it suffices to consider the vertices. 

Fix $x\in V(M_T)$. Let $G$ be the graph whose vertices are the triangle copies containing $x$, where two copies are adjacent if they are glued along an edge containing $x$. Clearly, $G$ has maximum degree at most two. We claim that $G$ is connected. Otherwise, since all vertex identifications are induced by edge gluings, the copies of $x$ belonging to different components of $G$ could not have been identified, a contradiction.

Thus $G$ is either a path (possibly a single vertex) or a cycle. Accordingly, the triangle copies around $x$ are glued in a linear or cyclic order, giving a half-disk or disk neighbourhood of $x$, respectively. Hence $|M_T|$ is a compact surface, and the $f(T)$ triangle copies form a triangular map on it.

\textup{(ii)} By Fact~\ref{fact:local}\textup{(i)}, every point of $\Reg(T)$ lies in the interior of a triangle, lies in the interior of an edge of degree two, or is a vertex whose link is a cycle. In the first two cases, the construction of $M_T$ leaves a neighbourhood of the point unchanged. In the third case, every edge incident with the vertex has degree two, and all triangles containing the vertex are glued together in their original cyclic order. Thus every point of $\Reg(T)$ has an open disk neighbourhood whose preimage is mapped homeomorphically onto it by $\nu_T$. It follows that the restriction of $\nu_T$ to $R_T$ is a homeomorphism onto $\Reg(T)$.

\textup{(iii)} The preceding argument shows that $R_T$ lies in the interior of $|M_T|$. Conversely, every interior point of $|M_T|$ other than a vertex lies in the interior of a triangle or a glued edge and hence belongs to $R_T$. Thus $R_T$ is obtained from the interior of $|M_T|$ by removing finitely many vertices.

At each point of $|M_T|$, choose a nested neighbourhood basis of disks or half-disks centred at that point and containing no other vertices. Their intersections with $R_T$ are disks, punctured disks or half-disks with the straight boundary removed. Each of these sets is nonempty and connected, proving the remaining assertions.
\end{proof}

\Needspace{5\baselineskip}
We next show that $|T|$ determines both the surface $|M_T|$ and the projection $\nu_T$ up to homeomorphism.

\begin{lemma}\label{lem:surface-lift}
Let $T$ and $T'$ be triangulations of $|X|$. Every homeomorphism $h:|T|\to |T'|$ lifts to a unique homeomorphism $\widetilde h:|M_T|\to |M_{T'}|$ satisfying $\nu_{T'}\circ\widetilde h=h\circ\nu_T$.
\end{lemma}

\begin{proof}
Since $h$ maps $\Reg(T)$ onto $\Reg(T')$, Lemma~\ref{lem:surface-decomposition}\textup{(ii)} gives a homeomorphism $g:R_T\to R_{T'}$ defined by $g=(\nu_{T'}|_{R_{T'}})^{-1}\circ h\circ(\nu_T|_{R_T})$. Any lift of $h$ must agree with $g$ on $R_T$, so uniqueness follows from the density of $R_T$.

Let $\Gamma$ be the closure of the graph of $g$ in $|M_T|\times |M_{T'}|$. Fix $y\in |M_T|$ and choose a nested neighbourhood basis $(U_i)_{i\ge1}$ at $y$ as in Lemma~\ref{lem:surface-decomposition}\textup{(iii)}. We claim that there is a unique $z\in |M_{T'}|$ such that $(y,z)\in\Gamma$. Since $(U_i)_{i\ge1}$ is a neighbourhood basis at $y$, the definition of $\Gamma$ gives
\[
\{z\in |M_{T'}|:(y,z)\in\Gamma\}
=\bigcap_{i\ge1}\overline{g(U_i\cap R_T)}.
\]
Indeed, $(y,z)\in\Gamma$ if and only if every neighbourhood of $z$ meets $g(U_i\cap R_T)$ for every $i$. The sets on the right are nested, nonempty, compact and connected, so their intersection is nonempty and connected. By continuity, $\nu_{T'}(z)=h(\nu_T(y))$ for every $(y,z)\in\Gamma$. The intersection is therefore contained in the finite set $\nu_{T'}^{-1}(h(\nu_T(y)))$ and must be a singleton.

Thus the first projection $\Gamma\to |M_T|$ is a continuous bijection from a compact space to a Hausdorff space, and hence a homeomorphism. Applying the same argument to $g^{-1}$ shows that the second projection is also a homeomorphism. Hence $\Gamma$ is the graph of the desired lift $\widetilde h$.
\end{proof}

By Lemma~\ref{lem:surface-lift}, the components of $|M_T|$ have fixed homeomorphism types, say $S_1,\ldots,S_r$, listed with multiplicity. For each $T$, order the components of $|M_T|$ accordingly, breaking ties arbitrarily.

\subsection{Recovering the triangulation}\label{subsec:reconstruction}

To recover $T$ from $M_T$, we need to determine which points of $|M_T|$ have the same image under $\nu_T$. By Lemma~\ref{lem:surface-decomposition}\textup{(ii)}, it suffices to consider the preimage of $\Sigma(T)$. By Fact~\ref{fact:local}\textup{(i)}, $\Sigma(T)$ is a finite graph whose vertices are the vertices of $T$ whose links are not cycles and whose edges are the edges of $T$ of degree different from two.

The main difficulty is that $\Sigma(T)$ may have arbitrarily many edges even for fixed $X$. To overcome this difficulty, we mark a bounded number of vertices of $\Sigma(T)$ so that each component of the remaining graph is an open interval whose preimage consists of boundary arcs with the same edge subdivision. Once we specify which arcs have the same image and their relative directions, the identification of their edges is uniquely determined. The following lemma establishes the existence of such a marking.

\begin{lemma}\label{lem:surface-marks}
There is an integer $k\ge0$ depending only on the homeomorphism type of $|X|$ such that, for every triangulation $T$ of $|X|$, one can choose a set $Z\subseteq V(T)\cap\Sigma(T)$ with the following properties.
\begin{enumerate}
\item[\textup{(i)}] The set $\nu_T^{-1}(Z)$ consists of exactly $k$ vertices of $M_T$.
\item[\textup{(ii)}] Each connected component $I$ of $\Sigma(T)\setminus Z$ is an open interval, and each connected component of $\nu_T^{-1}(I)$ is mapped homeomorphically onto $I$ by $\nu_T$.
\item[\textup{(iii)}] Every boundary component of $|M_T|$ meets $\nu_T^{-1}(Z)$.
\end{enumerate}
\end{lemma}

\begin{proof}
Let $Z_0$ consist of the points of $\Sigma(T)$ having no open neighbourhood $U$ in $\Sigma(T)$ with both of the following properties.
\begin{enumerate}
\item[\textup{(a)}] $U$ is homeomorphic to an open interval.
\item[\textup{(b)}] The preimage $\nu_T^{-1}(U)$ is a disjoint union of open arcs in $\partial|M_T|$, each mapped homeomorphically onto $U$ by $\nu_T$.
\end{enumerate}
Every interior point of an edge of $\Sigma(T)$ has such a neighbourhood, since each copy of that edge was left unglued. Hence $Z_0\subseteq V(T)$. By \textup{(a)}, removing $Z_0$ from the finite graph $\Sigma(T)$ leaves only open intervals and circles. Add one vertex of $T$ from each such circle to $Z_0$ to obtain $Z$.

\textup{(i)} Let $h:|T|\to |T'|$ be a homeomorphism between two triangulations of $|X|$. By Lemma~\ref{lem:surface-lift}, its lift maps boundary to boundary and takes $\nu_T^{-1}(x)$ bijectively onto $\nu_{T'}^{-1}(h(x))$ for every $x\in |T|$. Hence $h$ preserves \textup{(a)} and \textup{(b)}, matching the sets $Z_0$ and the remaining circle components. By \textup{(b)}, the function $x\mapsto |\nu_T^{-1}(x)|$ is locally constant on $\Sigma(T)\setminus Z_0$ and hence constant on each of its connected components. Thus $k=|\nu_T^{-1}(Z)|$ is independent of both the triangulation and the choice of the additional vertices. All preimages of vertices are vertices by construction.

\textup{(ii)} By the choice of $Z$, every connected component $I$ of $\Sigma(T)\setminus Z$ is an open interval. By \textup{(b)}, the two boundary edges incident with any vertex in $\nu_T^{-1}(I)$ map to opposite sides of its image in $I$. Thus, starting from any boundary edge over $I$ and following the boundary in both directions, we traverse the successive edges of $I$ until reaching its two ends. Hence each connected component of $\nu_T^{-1}(I)$ is mapped homeomorphically onto $I$.

\textup{(iii)} By Lemma~\ref{lem:surface-decomposition}\textup{(iii)} and \textup{(b)}, we have $\partial|M_T|\setminus\nu_T^{-1}(Z)=\nu_T^{-1}(\Sigma(T)\setminus Z)$. By \textup{(ii)}, every connected component of this set is an open arc. Hence every boundary circle meets $\nu_T^{-1}(Z)$.
\end{proof}

We mark all vertices in $\nu_T^{-1}(Z)$, including those in the interior of $|M_T|$. For example, if two triangulated spheres meet at a single vertex, its two preimages are interior vertices. We must identify these vertices even though there are no boundary edges to glue.

\begin{lemma}\label{lem:reconstruction}
There exist a constant $C_X>0$ and a nonnegative integer $k$, both depending only on $|X|$, such that at most $C_X f^k$ triangulations of $|X|$, counted up to simplicial isomorphism, can be recovered from any ordered tuple of triangular maps on $S_1,\ldots,S_r$ with $f$ faces in total.
\end{lemma}

\begin{proof}
Let $k$ be the integer given by Lemma~\ref{lem:surface-marks}. Fix an ordered tuple $(M_1,\ldots,M_r)$ of triangular maps on $S_1,\ldots,S_r$, respectively, with $f$ faces in total. We bound the number of triangulations $T$ of $|X|$ that can be recovered from this tuple. Throughout the proof, fix a direction on each boundary circle of $S_1,\ldots,S_r$.

\emph{Recording the identifications.} Let $T$ be a triangulation of $|X|$ whose decomposition gives $(M_1,\ldots,M_r)$ up to equivalence. For each $i\in[r]$, identify the triangular map on the $i$th component of $|M_T|$ with $M_i$ via a homeomorphism preserving vertices, edges and faces.

Choose $Z$ as in Lemma~\ref{lem:surface-marks}. Label the $k$ vertices of $\nu_T^{-1}(Z)$ by $m_1,\ldots,m_k$ and record their positions in $M_1,\ldots,M_r$. Let $\pi$ partition the marked vertices according to their images under $\nu_T$.

By Lemma~\ref{lem:surface-marks}\textup{(iii)}, every boundary circle contains at least one marked vertex. Cut each boundary circle at its marked vertices into paths between consecutive marked vertices. A boundary circle with a single marked vertex gives one path whose endpoints coincide.

By Lemma~\ref{lem:surface-marks}\textup{(ii)}, $\nu_T$ maps the interior of each path homeomorphically onto a component of $\Sigma(T)\setminus Z$. Let $\rho$ partition the paths according to the images of their interiors under $\nu_T$. For each class of $\rho$, orient the paths in this class so that their images under $\nu_T$ have the same direction. Record the partitions $\pi$ and $\rho$ and the direction of each path.

\emph{Recovering $T$.} First identify the marked vertices in each class of $\pi$. Since $\nu_T$ maps each boundary edge homeomorphically onto an edge of $T$, the directed paths in each class of $\rho$ have the same length and traverse the same sequence of edges of $T$. Glue these paths together by identifying their first edges, then their second edges, and so on, respecting their directions (Figure~\ref{fig:boundary-gluing}).

These two steps recover exactly the vertex identifications made by $\nu_T$ over $Z$ and $\Sigma(T)\setminus Z$, respectively. By Lemma~\ref{lem:surface-decomposition}\textup{(ii)}, no further identifications are needed over $\Reg(T)$. We have therefore recovered the vertex set of each triangle of $T$. Since $T$ is pure, these triangles and their faces determine $T$ up to simplicial isomorphism.

\begin{figure}[htbp]
\centering
\begin{tikzpicture}[x=1cm,y=1cm,line cap=round,line join=round,font=\small]
\node at (2.9,2.4) {Boundary paths in the surface pieces};
\node at (10.1,2.4) {The reconstructed neighbourhood};
\begin{scope}[xshift=-0.45cm]
\shade[left color=branchblue!9,right color=branchblue!28,draw=branchblue!80,line width=.6pt] (0.1880,-1.3500) -- (1.5380,-1.7145) -- (1.8620,0.9855) -- (0.5120,1.3500) -- cycle;
\draw[branchblue!65,line width=.4pt] (0.8630,-1.5323) -- (1.1870,1.1678);
\draw[branchblue!65,line width=.4pt] (0.3500,0.0000) -- (1.7000,-0.3645);
\draw[branchblue!65,line width=.4pt] (0.1880,-1.3500) -- (1.0250,-0.1823);
\draw[branchblue!65,line width=.4pt] (0.8630,-1.5323) -- (1.7000,-0.3645);
\draw[branchblue!65,line width=.4pt] (0.3500,0.0000) -- (1.1870,1.1678);
\draw[branchblue!65,line width=.4pt] (1.0250,-0.1823) -- (1.8620,0.9855);
\draw[branchblue,line width=1.3pt] (0.1880,-1.3500) -- (0.5120,1.3500);
\draw[branchblue,-{Stealth[length=1.7mm]},line width=1pt] (0.3944,0.3700) -- (0.4400,0.7500);
\fill (0.1880,-1.3500) circle[radius=2pt];
\fill (0.5120,1.3500) circle[radius=2pt];
\draw[fill=white,line width=.7pt] (0.3500,0.0000) circle[radius=1.8pt];
\node[below=4pt] at (0.1880,-1.3500) {$m_1$};
\node[above=4pt] at (0.5120,1.3500) {$m_2$};
\node[left=4pt] at (0.4400,0.7500) {$P_1$};
\end{scope}
\shade[left color=branchgreen!9,right color=branchgreen!28,draw=branchgreen!80,line width=.6pt] (2.1880,-1.3500) -- (3.5380,-1.7145) -- (3.8620,0.9855) -- (2.5120,1.3500) -- cycle;
\draw[branchgreen!65,line width=.4pt] (2.8630,-1.5323) -- (3.1870,1.1678);
\draw[branchgreen!65,line width=.4pt] (2.3500,0.0000) -- (3.7000,-0.3645);
\draw[branchgreen!65,line width=.4pt] (2.1880,-1.3500) -- (3.0250,-0.1823);
\draw[branchgreen!65,line width=.4pt] (2.8630,-1.5323) -- (3.7000,-0.3645);
\draw[branchgreen!65,line width=.4pt] (2.3500,0.0000) -- (3.1870,1.1678);
\draw[branchgreen!65,line width=.4pt] (3.0250,-0.1823) -- (3.8620,0.9855);
\draw[branchgreen,line width=1.3pt] (2.1880,-1.3500) -- (2.5120,1.3500);
\draw[branchgreen,-{Stealth[length=1.7mm]},line width=1pt] (2.3944,0.3700) -- (2.4400,0.7500);
\fill (2.1880,-1.3500) circle[radius=2pt];
\fill (2.5120,1.3500) circle[radius=2pt];
\draw[fill=white,line width=.7pt] (2.3500,0.0000) circle[radius=1.8pt];
\node[below=4pt] at (2.1880,-1.3500) {$m_3$};
\node[above=4pt] at (2.5120,1.3500) {$m_4$};
\node[left=4pt] at (2.4400,0.7500) {$P_3$};
\begin{scope}[xshift=0.45cm]
\shade[left color=branchochre!9,right color=branchochre!28,draw=branchochre!80,line width=.6pt] (4.1880,-1.3500) -- (5.5380,-1.7145) -- (5.8620,0.9855) -- (4.5120,1.3500) -- cycle;
\draw[branchochre!65,line width=.4pt] (4.8630,-1.5323) -- (5.1870,1.1678);
\draw[branchochre!65,line width=.4pt] (4.3500,0.0000) -- (5.7000,-0.3645);
\draw[branchochre!65,line width=.4pt] (4.1880,-1.3500) -- (5.0250,-0.1823);
\draw[branchochre!65,line width=.4pt] (4.8630,-1.5323) -- (5.7000,-0.3645);
\draw[branchochre!65,line width=.4pt] (4.3500,0.0000) -- (5.1870,1.1678);
\draw[branchochre!65,line width=.4pt] (5.0250,-0.1823) -- (5.8620,0.9855);
\draw[branchochre,line width=1.3pt] (4.1880,-1.3500) -- (4.5120,1.3500);
\draw[branchochre,-{Stealth[length=1.7mm]},line width=1pt] (4.3944,0.3700) -- (4.4400,0.7500);
\fill (4.1880,-1.3500) circle[radius=2pt];
\fill (4.5120,1.3500) circle[radius=2pt];
\draw[fill=white,line width=.7pt] (4.3500,0.0000) circle[radius=1.8pt];
\node[below=4pt] at (4.1880,-1.3500) {$m_5$};
\node[above=4pt] at (4.5120,1.3500) {$m_6$};
\node[left=4pt] at (4.4400,0.7500) {$P_5$};
\end{scope}
\draw[-{Stealth[length=2.3mm]},line width=.8pt] (6.65,0)--(8.10,0)
  node[midway,above=5pt] {glue};
\shade[left color=branchgreen!9,right color=branchgreen!28,draw=branchgreen!80,line width=.6pt] (9.8380,-1.0800) -- (10.7155,-0.2025) -- (11.0395,1.9575) -- (10.1620,1.0800) -- cycle;
\draw[branchgreen!65,line width=.4pt] (10.2767,-0.6412) -- (10.6008,1.5188);
\draw[branchgreen!65,line width=.4pt] (10.0000,0.0000) -- (10.8775,0.8775);
\draw[branchgreen!65,line width=.4pt] (9.8380,-1.0800) -- (10.4388,0.4388);
\draw[branchgreen!65,line width=.4pt] (10.2767,-0.6412) -- (10.8775,0.8775);
\draw[branchgreen!65,line width=.4pt] (10.0000,0.0000) -- (10.6008,1.5188);
\draw[branchgreen!65,line width=.4pt] (10.4388,0.4388) -- (11.0395,1.9575);
\shade[left color=branchblue!9,right color=branchblue!28,draw=branchblue!80,line width=.6pt] (9.8380,-1.0800) -- (10.5450,-2.0449) -- (10.8690,0.1151) -- (10.1620,1.0800) -- cycle;
\draw[branchblue!65,line width=.4pt] (10.1915,-1.5624) -- (10.5155,0.5976);
\draw[branchblue!65,line width=.4pt] (10.0000,0.0000) -- (10.7070,-0.9649);
\draw[branchblue!65,line width=.4pt] (9.8380,-1.0800) -- (10.3535,-0.4824);
\draw[branchblue!65,line width=.4pt] (10.1915,-1.5624) -- (10.7070,-0.9649);
\draw[branchblue!65,line width=.4pt] (10.0000,0.0000) -- (10.5155,0.5976);
\draw[branchblue!65,line width=.4pt] (10.3535,-0.4824) -- (10.8690,0.1151);
\shade[left color=branchochre!9,right color=branchochre!28,draw=branchochre!80,line width=.6pt] (9.8380,-1.0800) -- (8.2535,-0.9926) -- (8.5775,1.1674) -- (10.1620,1.0800) -- cycle;
\draw[branchochre!65,line width=.4pt] (9.0457,-1.0363) -- (9.3697,1.1237);
\draw[branchochre!65,line width=.4pt] (10.0000,0.0000) -- (8.4155,0.0874);
\draw[branchochre!65,line width=.4pt] (9.8380,-1.0800) -- (9.2077,0.0437);
\draw[branchochre!65,line width=.4pt] (9.0457,-1.0363) -- (8.4155,0.0874);
\draw[branchochre!65,line width=.4pt] (10.0000,0.0000) -- (9.3697,1.1237);
\draw[branchochre!65,line width=.4pt] (9.2077,0.0437) -- (8.5775,1.1674);
\draw[black!85,line width=1.2pt] (9.838,-1.08)--(10.162,1.08);
\draw[-{Stealth[length=1.8mm]},line width=1.1pt] (10.0444,.296)--(10.09,.6);
\foreach \xx/\yy in {9.838/-1.08,10.162/1.08}
  \fill (\xx,\yy) circle[radius=2.1pt];
\draw[fill=white,line width=.8pt] (10,0) circle[radius=2pt];
\node at (10,-2.35) {A singular interval};
\node at (2.9,-2.35) {Equal lengths, aligned directions};
\end{tikzpicture}
\caption{The paths $P_1,P_3,P_5$ belong to the same class of $\rho$. Their initial marks $m_1,m_3,m_5$ form one class of $\pi$ and their terminal marks $m_2,m_4,m_6$ form another. The arrows specify the order in which to match the edges.}
\label{fig:boundary-gluing}
\end{figure}
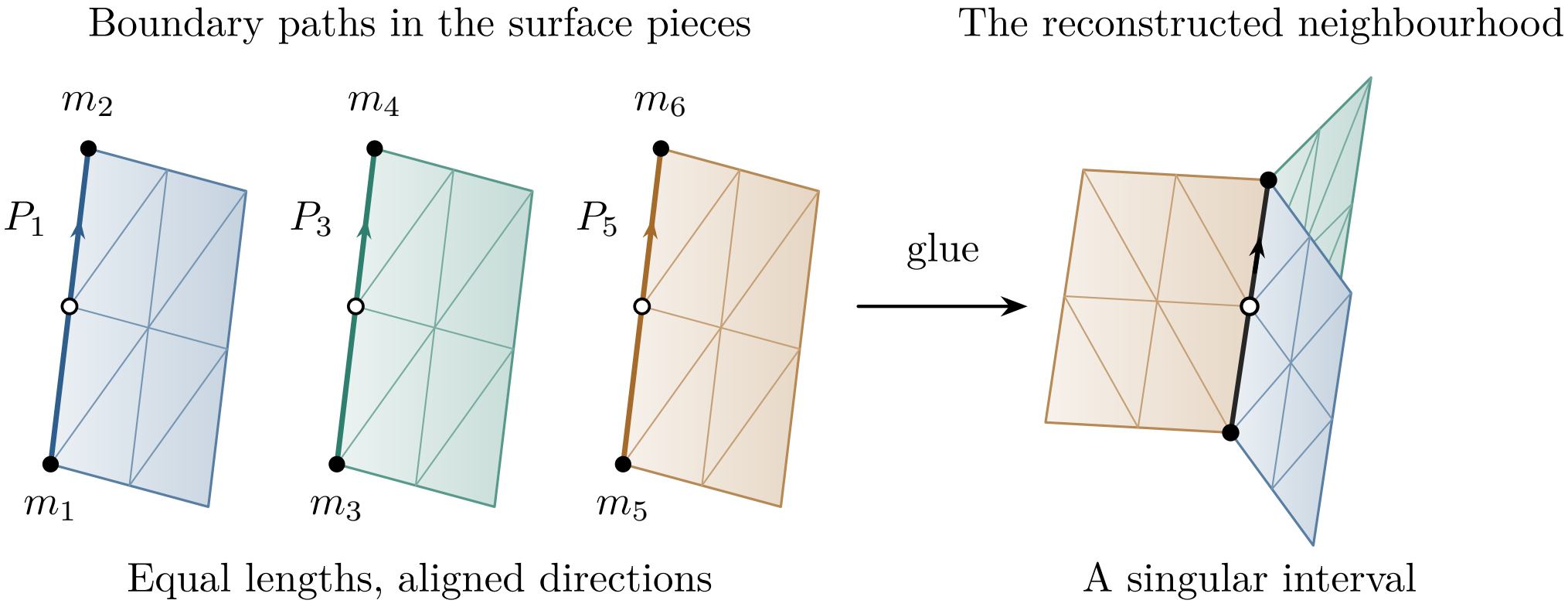

\emph{Counting the choices.} The maps $M_1,\ldots,M_r$ have at most $3f$ vertices in total, so there are at most $(3f)^k$ choices for the positions of the marked vertices $m_1,\ldots,m_k$. Once these positions are fixed, all the boundary paths are determined. Since each boundary circle contains as many paths as marked vertices, there are at most $k$ paths and hence at most $2^k$ choices for their directions.

Let $B_k$ denote the number of partitions of a $k$-element set, with $B_0=1$. Since there are $k$ marked vertices and at most $k$ boundary paths, there are at most $B_k$ choices for each of $\pi$ and $\rho$. As each choice of the recorded data determines at most one triangulation of $|X|$ up to simplicial isomorphism, the number of triangulations that can be recovered from $(M_1,\ldots,M_r)$ is at most
\[
(3f)^k 2^k B_k^2=C_X f^k,
\]
where $C_X=6^k B_k^2$ depends only on $|X|$.
\end{proof}

\subsection{Proof of Theorem~\ref{thm:count}}\label{subsec:proof-count}

By Lemmas~\ref{lem:surface-decomposition} and~\ref{lem:surface-lift}, every triangulation of $|X|$ with $f$ triangles gives an ordered tuple of triangular maps on $S_1,\ldots,S_r$ with $f$ faces in total. For fixed positive face counts $f_1,\ldots,f_r$ with sum $f$, there are $\prod_{i=1}^r m_{S_i}(f_i)$ such tuples. Applying Lemma~\ref{lem:reconstruction} to each tuple gives
\begin{equation}\label{eq:surface-reduction}
a_X(f)\le C_X f^k \sum_{\substack{f_1+\cdots+f_r=f\\ f_i\ge1}}\prod_{i=1}^r m_{S_i}(f_i).
\end{equation}
Let $C=\max_{1\le i\le r} C_{S_i}$, where the constants $C_{S_i}$ are given by Lemma~\ref{lem:surfacecount}. Each product in~\eqref{eq:surface-reduction} is at most $C^{f_1+\cdots+f_r}=C^f$. There are at most $f^{r-1}$ choices for the first $r-1$ face counts, which determine the last one. Hence
\[
a_X(f)\le C_X f^{k+r-1} C^f\le A_X^f
\]
for some $A_X>1$, since $C_X$, $k$, $r$ and $C$ depend only on $|X|$.\qed

\section{The upper bound}\label{sec:upper}

We regard a $3$-uniform hypergraph $H$ as the complex generated by its triples, retaining isolated vertices. For distinct vertices $x,y$, the codegree $d_H(xy)$ is the number of triples of $H$ containing $xy$. For each $y\in V(L_H(x))$, we have $\deg_{L_H(x)}(y)=d_H(xy)$. For a graph $G$ and a set $A\subseteq V(G)$, let $G[A]$ denote the subgraph induced by $A$, and let $e(G[A])$ be its number of edges. For disjoint sets $A,B\subseteq V(G)$, let $e_G(A,B)$ denote the number of edges between them. For a connected graph $G$, its \emph{diameter} $\operatorname{diam}(G)$ is the maximum length of a shortest path between two vertices, where path lengths are measured in edges.

The upper bound in Theorem~\ref{thm:main} is proved by a cleaning-and-embedding argument. Starting from a $3$-uniform hypergraph with at least $n^{2+\delta}$ triples, we first delete triples associated with pairs of small codegree and sparse cuts in vertex links. This is the sparse-cut pruning used in expander decompositions~\cite{SW}, applied simultaneously to all vertex links. The resulting subhypergraph has large pair-codegrees, while its link components remain connected with small diameter even after deleting a small set of vertices. Since $X$ contains no core, Fact~\ref{fact:collapse} gives a sequence of collapses from $X$ to a graph. We then embed a subdivision of this graph and reverse the collapse sequence. Each reverse collapse is realized by attaching a triangulated disk along the image of a two-edge path. The following two lemmas in Subsection~\ref{subsec:2lemmas} establish the properties needed for these two steps.

\subsection{Cleaning and disk extension}\label{subsec:2lemmas}

The first lemma performs the cleaning step. Its two conclusions provide, respectively, sufficiently many choices for completing an edge to a triangle and sufficiently robust connectivity in each vertex-link component for constructing short paths.

\begin{lemma}\label{lem:links}
For every fixed $\delta\in(0,1)$ and all sufficiently large $n$ depending on $\delta$, every $n$-vertex $3$-uniform hypergraph with at least $n^{2+\delta}$ triples contains a subhypergraph $J$ with at least one triple and the following properties.
\begin{enumerate}
\item[\textup{(i)}] Every pair contained in a triple of $J$ has codegree at least $n^{\delta/2}$ in $J$.
\item[\textup{(ii)}] For every $v\in V(J)$ and every connected component $G$ of $L_J(v)$, the graph $G-S$ is connected and has diameter $O((\log n)^3)$ for every $S\subseteq V(G)$ with $|S|\le n^{\delta/4}$.
\end{enumerate}
\end{lemma}

\begin{proof}
For a graph $G$ without isolated vertices and a set $A\subseteq V(G)$, write $\operatorname{vol}_G(A)=\sum_{x\in A}d_G(x)$. The \emph{conductance} of $G$ is
\[
\Phi(G)=\min_{\substack{V(G)=A\sqcup B\\A,B\ne\varnothing}}
\frac{e_G(A,B)}{\min\{\operatorname{vol}_G(A),\operatorname{vol}_G(B)\}}.
\]
By the standard conductance--diameter bound~\cite[p.~1659]{CLP}, a graph on at most $n$ vertices with conductance at least $\phi>0$ has diameter $O(\phi^{-1}\log n)$.

Let $H$ be the given hypergraph, let $m=|H|\ge n^{2+\delta}$, and put $\eta=(\log n)^{-2}$. Starting from $H$, repeatedly perform either of the following operations, where $H'$ denotes the current hypergraph: (a) if a pair $xy$ has current codegree $0<d_{H'}(xy)<n^{\delta/2}$, delete all triples containing $xy$; (b) if a connected component $G$ of the current link $L_{H'}(x)$ has a \emph{sparse cut} $V(G)=A\sqcup B$ with $e_G(A,B)<\frac{\eta}{2+\eta}\min\{\operatorname{vol}_G(A),\operatorname{vol}_G(B)\}$, delete all triples $xyz$ for which $yz$ is an edge of $G$ joining $A$ to $B$. Stop when neither operation applies.

Each pair can be selected for operation~(a) at most once, since its codegree becomes zero after all triples containing it are deleted and can never increase. Thus operation~(a) removes at most $\binom n2 n^{\delta/2}=o(m)$ triples.

We bound the number of triples removed by operation~(b) using a charging argument. Consider a sparse cut $V(G)=A\sqcup B$ in a current link component $G$, and choose $C\in\{A,B\}$ with fewer internal edges, so that $e(G[C])\le e(G[V(G)\setminus C])$. Since $\operatorname{vol}_G(C)=2e(G[C])+e_G(A,B)$, this side also has minimum volume. The sparse-cut condition therefore gives $e_G(A,B)<\frac{\eta}{2+\eta}(2e(G[C])+e_G(A,B))$, and hence $e_G(A,B)<\eta e(G[C])$. Each crossing edge $yz$ corresponds to one deleted triple $xyz$. Assign one unit of charge for each deleted triple equally among the edges of $G[C]$. Thus every edge of $G[C]$ receives a total charge of $e_G(A,B)/e(G[C])<\eta$ in this operation.

After the deletion, every edge of $G[C]$ remains in a connected component of the updated link with at most $e(G[C])\le e(G)/2$ edges, where $e(G)$ denotes the number of edges in the component before the deletion. Subsequent deletions can only split or shrink link components. Hence, whenever an edge receives a charge, the number of edges in its component is at least halved. Since every initial link has at most $\binom{n-1}{2}$ edges, each edge is charged at most $O(\log n)$ times. Since each deleted triple contributes one unit of charge, the total number of triples removed by operation~(b) equals the total charge assigned. As there are $3m$ initial link edges, each charged at most $O(\log n)$ times with less than $\eta$ per charge, operation~(b) removes $O(m\eta\log n)=o(m)$ triples. Together, the two operations remove $o(m)$ triples, so the resulting hypergraph $J$ contains at least one triple. By the stopping rule, $J$ satisfies \textup{(i)}.

It remains to verify \textup{(ii)}. Fix $v\in V(J)$ and a connected component $G$ of $L_J(v)$. By the link-degree identity and \textup{(i)}, every $y\in V(G)$ satisfies $\deg_G(y)=d_J(vy)\ge n^{\delta/2}$. In particular, $G$ has no isolated vertices. Since the deletion process has stopped, $G$ has no sparse cut, so $\Phi(G)\ge\eta/(2+\eta)\ge\eta/3$ for sufficiently large $n$.

Let $S\subseteq V(G)$ with $|S|\le n^{\delta/4}$, and put $G'=G-S$. Since every vertex of $G$ has degree at least $n^{\delta/2}$, the graph $G'$ is nonempty and every vertex of $G'$ has degree at least $n^{\delta/2}-|S|\ge n^{\delta/2}/2$ for sufficiently large $n$. Consider any cut $V(G')=A\sqcup B$, labelled so that $\operatorname{vol}_{G'}(A)\le\operatorname{vol}_{G'}(B)$. Both sides of the corresponding cut $(A,B\cup S)$ in $G$ have volume at least $\operatorname{vol}_{G'}(A)$. Since $\Phi(G)\ge\eta/3$, we have $e_G(A,B\cup S)\ge\frac{\eta}{3}\operatorname{vol}_{G'}(A)$. At most $|A||S|$ edges of this cut join $A$ to $S$, while the minimum degree bound gives $|A|\le 2n^{-\delta/2}\operatorname{vol}_{G'}(A)$. Consequently,
\[
\begin{aligned}
e_{G'}(A,B)
&\ge \frac{\eta}{3}\operatorname{vol}_{G'}(A)-|A||S|
\ge \left(\frac{\eta}{3}-2n^{-\delta/4}\right)\operatorname{vol}_{G'}(A)\\
&\ge \frac{\eta}{4}\operatorname{vol}_{G'}(A)
\end{aligned}
\]
for sufficiently large $n$. Thus $G'$ has conductance at least $\eta/4$ and is connected. The conductance--diameter bound gives $\operatorname{diam}(G')=O(\eta^{-1}\log n)=O((\log n)^3)$, proving \textup{(ii)}.
\end{proof}

We next formalize the disk-extension step used to reverse the collapse sequence. For a subcomplex $K\subseteq J$, we say that $K$ satisfies the \emph{link condition} if, for every nonisolated vertex $v$ of $K$, all its neighbours in $K$ lie in the same connected component of $L_J(v)$. This condition ensures that the two neighbours of an internal vertex of a path can be joined within a common link component. The following lemma shows that such a path can be filled by a triangulated disk while preserving the link condition and controlling the number of new vertices.

\begin{lemma}\label{lem:disk-extension}
Let $J$ satisfy \textup{(i)} and \textup{(ii)} of Lemma~\ref{lem:links}, and let $D\ge1$ be an integer upper bound on the diameters in \textup{(ii)}. Let $K\subseteq J$ be a subcomplex satisfying the link condition, and let $P=x_0x_1\cdots x_\ell$ be a simple path in $K$, where $\ell\ge2$. If $v(K)+\ell D\le n^{\delta/4}$, then there exists a triangulated disk $\Delta\subseteq J$ such that:
\begin{enumerate}
\item $\Delta\cap K=P$ as subcomplexes;
\item $\partial\Delta=P\cup P'$, where $P'$ is an $x_0$--$x_\ell$ path whose internal vertices lie outside $K$;
\item $|V(\Delta)\setminus V(K)|\le\ell D$;
\item $K\cup\Delta$ satisfies the link condition.
\end{enumerate}
\end{lemma}

\begin{proof}
Write $M=v(K)$. Since $K\subseteq J$ and $J$ is the complex generated by its triples, every edge of $P$ is contained in a triple of $J$. By Lemma~\ref{lem:links}\textup{(i)}, each edge $x_{i-1}x_i$ therefore has at least $n^{\delta/2}$ possible third vertices. Choose $z_1,\ldots,z_\ell$ successively so that $x_{i-1}x_iz_i\in J$, with all $z_i$ distinct and outside $K$. At each choice, at most $M+\ell-1\le M+\ell D\le n^{\delta/4}<n^{\delta/2}$ vertices are forbidden. Hence all these choices are possible.

For each $1\le i<\ell$, the link condition at $x_i$ puts $x_{i-1}$ and $x_{i+1}$ in the same connected component $C_i$ of $L_J(x_i)$. The triples $x_{i-1}x_iz_i$ and $x_ix_{i+1}z_{i+1}$ imply that $z_i$ and $z_{i+1}$ also belong to $C_i$.

We choose paths $Q_i$ successively for $i=1,\ldots,\ell-1$. Each $Q_i$ is a simple path in $C_i$ joining $z_i$ to $z_{i+1}$, of length at most $D$, and avoids $V(K)$, all $z_r$ other than its endpoints, and the internal vertices of the previously chosen paths. At the $i$th step, let $S_i$ be the set of these forbidden vertices in $C_i$. Since each previously chosen path has length at most $D$, it has at most $D-1$ internal vertices. Thus
\[
|S_i|\le M+(\ell-2)+(i-1)(D-1)
\le M+\ell D\le n^{\delta/4}.
\]
By Lemma~\ref{lem:links}\textup{(ii)}, $C_i-S_i$ is connected and has diameter at most $D$. Hence we can choose $Q_i$ as required. In particular, the paths $Q_i$ have pairwise disjoint interiors and avoid $K$ and all $z_r$ except their endpoints.

We now construct $\Delta$ (see Figure~\ref{fig:path-disk} for the case $\ell=3$). For each $i$, write the vertex sequence of $Q_i$ as $Q_i=(y_{i,0},y_{i,1},\ldots,y_{i,t_i})$, where $y_{i,0}=z_i$, $y_{i,t_i}=z_{i+1}$, and $t_i\le D$. Let $x_i*Q_i$ denote the fan consisting of the triangles $x_iy_{i,r-1}y_{i,r}$ for $1\le r\le t_i$, together with their faces. All these triangles belong to $J$, since the edges of $Q_i$ lie in $L_J(x_i)$. The triangle $x_0x_1z_1$ and each triangle $x_ix_{i+1}z_{i+1}$ also belong to $J$ by the choice of the $z_i$.

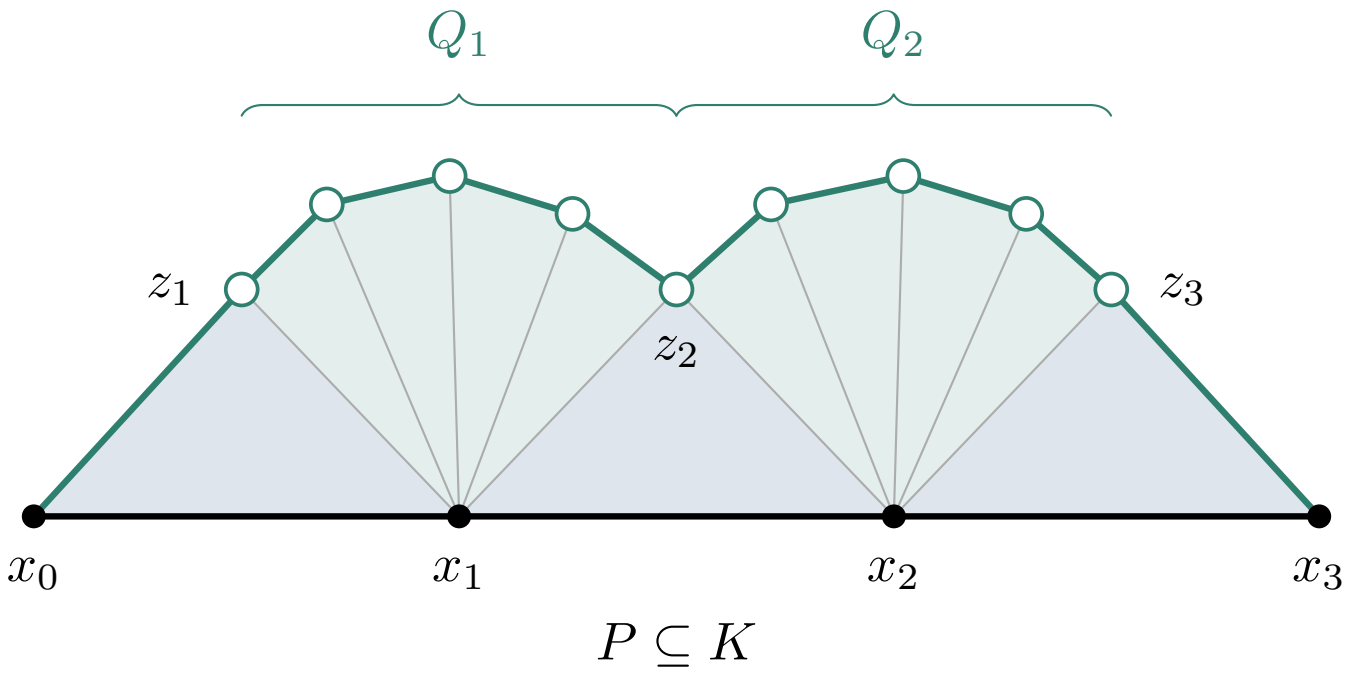
\begin{figure}[htbp]
\centering
\begin{tikzpicture}[scale=1.25,line join=round,line cap=round,font=\small]
\coordinate (x0) at (0,0); \coordinate (x1) at (2.25,0);
\coordinate (x2) at (4.55,0); \coordinate (x3) at (6.8,0);
\coordinate (z1) at (1.1,1.2); \coordinate (z2) at (3.4,1.2);
\coordinate (z3) at (5.7,1.2);
\coordinate (a1) at (1.55,1.65); \coordinate (a2) at (2.2,1.8);
\coordinate (a3) at (2.85,1.6);
\coordinate (b1) at (3.9,1.65); \coordinate (b2) at (4.6,1.8);
\coordinate (b3) at (5.25,1.6);
\fill[branchblue!16] (x0)--(x1)--(z1)--cycle;
\fill[branchblue!16] (x1)--(x2)--(z2)--cycle;
\fill[branchblue!16] (x2)--(x3)--(z3)--cycle;
\fill[branchgreen!13] (x1)--(z1)--(a1)--(a2)--(a3)--(z2)--cycle;
\fill[branchgreen!13] (x2)--(z2)--(b1)--(b2)--(b3)--(z3)--cycle;
\foreach \p in {z1,a1,a2,a3,z2}{\draw[gray!65,thin] (x1)--(\p);}
\foreach \p in {z2,b1,b2,b3,z3}{\draw[gray!65,thin] (x2)--(\p);}
\draw[very thick] (x0)--(x1)--(x2)--(x3);
\draw[branchgreen,very thick] (x0)--(z1)--(a1)--(a2)--(a3)--(z2)--(b1)--(b2)--(b3)--(z3)--(x3);
\foreach \p/\i in {x0/0,x1/1,x2/2,x3/3}{\fill (\p) circle (1.8pt);\node[below=4pt] at (\p) {$x_{\i}$};}
\foreach \p in {z1,z2,z3}{\draw[branchgreen,fill=white,line width=.7pt] (\p) circle (2.4pt);}
\node[left=5pt] at (z1) {$z_1$};
\node[below=5pt] at (z2) {$z_2$};
\node[right=5pt] at (z3) {$z_3$};
\foreach \p in {a1,a2,a3,b1,b2,b3}{\draw[branchgreen,fill=white,line width=.7pt] (\p) circle (2.4pt);}
\draw[decorate,decoration={brace,amplitude=4pt},branchgreen] (1.1,2.12)--(3.4,2.12) node[midway,above=7pt] {$Q_1$};
\draw[decorate,decoration={brace,amplitude=4pt},branchgreen] (3.4,2.12)--(5.7,2.12) node[midway,above=7pt] {$Q_2$};
\node at (3.4,-.68) {$P\subseteq K$};
\end{tikzpicture}
\caption{The disk $\Delta$ attached along $P=x_0x_1x_2x_3$. Each fan $x_i*Q_i$ joins two successive triangles. The complementary boundary path $P'$ passes through $z_1,z_2,z_3$ in this order.}
\label{fig:path-disk}
\end{figure}

Start with the triangle $x_0x_1z_1$. For $i=1,\ldots,\ell-1$, attach the fan $x_i*Q_i$ along the edge $x_iz_i$, and then attach the triangle $x_ix_{i+1}z_{i+1}$ along the edge $x_iz_{i+1}$. By the avoidance conditions, each new piece meets the preceding union exactly in the edge along which it is attached. Thus the resulting complex is a triangulated disk $\Delta\subseteq J$. Its boundary consists of $P$ and the other boundary path $P'$, obtained by concatenating the edge $x_0z_1$, the paths $Q_1,\ldots,Q_{\ell-1}$, and the edge $z_\ell x_\ell$. 

Every vertex of $\Delta$ outside $K$ lies on $P'$. The only vertices of $\Delta$ belonging to $K$ are $x_0,\ldots,x_\ell$, and the only edges of $\Delta$ with both endpoints in $K$ are the consecutive edges of $P$. Hence $\Delta\cap K=P$.

Each path $Q_i$ has at most $D-1$ internal vertices. Therefore, $\Delta$ has at most $\ell+(\ell-1)(D-1)\le\ell D$ vertices outside $K$, proving the required vertex bound.

It remains to verify the link condition for $K\cup\Delta$. For an internal vertex $x_i$ of $P$, all its new neighbours lie on $Q_i$, and hence in $C_i$; its old neighbours also lie in $C_i$ by the link condition for $K$. At the endpoints $x_0$ and $x_\ell$, the only new neighbours are $z_1$ and $z_\ell$, respectively. The triples $x_0x_1z_1$ and $x_{\ell-1}x_\ell z_\ell$ show that these new neighbours are adjacent to the old path neighbours in the corresponding links, so the link condition is preserved. All other old vertices acquire no new neighbours.

Finally, every new vertex lies on the boundary of $\Delta$, so its link in $\Delta$ is a path. Since $\Delta\cap K=P$, the link of a new vertex in $K\cup\Delta$ is the same as its link in $\Delta$. Moreover, every triangle of $\Delta$ belongs to $J$, so this path is a subgraph of its link in $J$. Thus the link condition also holds at every new vertex, completing the proof.
\end{proof}

\subsection{Proof of the upper bound in Theorem~\ref{thm:main}}

Suppose that $X$ contains no core. Fix $\varepsilon>0$ and choose $0<\delta<\min\{\varepsilon,1\}$. Take $n$ sufficiently large in terms of $X$ and $\delta$. Let $H$ be an $n$-vertex complex with at least $n^{2+\delta}$ triangles. Apply Lemma~\ref{lem:links} to the $3$-uniform hypergraph formed by the triangles of $H$, and regard the resulting $J$ as a subcomplex of $H$. Let $D$ be an integer upper bound on the diameters in Lemma~\ref{lem:links}\textup{(ii)}, so that $D=O((\log n)^3)$.

By Fact~\ref{fact:collapse}, we may choose a sequence of $q=f(X)$ edge--triangle collapses
\[
X=X_q\searrow X_{q-1}\searrow\cdots\searrow X_0=F,
\]
where $F$ is a graph. We construct subcomplexes $K_j\subseteq J$ and homeomorphisms $h_j:|X_j|\to|K_j|$ extending one another and taking vertices to vertices and edges to paths.

\paragraph{Construction of $K_0$ and $h_0$.} We first construct $K_0$ as a subdivision of $F$. Since $J$ contains a triple, there exist a vertex $u$ and a connected component $G$ of $L_J(u)$ containing an edge. By Lemma~\ref{lem:links}\textup{(i)} and the link-degree identity, every vertex $y\in V(G)$ satisfies $\deg_G(y)=d_J(uy)\ge n^{\delta/2}$. In particular, $G$ has at least $n^{\delta/2}+1$ vertices, so we can choose distinct vertices of $G$ to represent the vertices of $F$.

Having chosen distinct vertices of $G$ to represent the vertices of $F$, we represent each edge of $F$ by a simple path in $G$, choosing these paths one at a time. For each edge, choose a path joining its two representing vertices and avoiding all other chosen vertices and the internal vertices of previously chosen paths. The number of excluded vertices is at most $v(F)+e(F)D=O_X((\log n)^3)<n^{\delta/4}$ for sufficiently large $n$. By Lemma~\ref{lem:links}\textup{(ii)}, the remaining graph is connected and has diameter at most $D$, so such a path of length at most $D$ always exists.

The resulting paths have pairwise disjoint interiors and meet only at common endpoints. Their union with the chosen vertices therefore forms a subdivision $K_0$ of $F$, with $v(K_0)\le v(F)+e(F)D$ and $e(K_0)\le e(F)D$. 
Since $K_0$ is a subdivision of $F$ constructed from paths in $G\subseteq L_J(u)$, every edge $vw$ of $K_0$ belongs to $L_J(u)$. Hence $uvw$ is a triple of $J$, and all vertices and edges of $K_0$ belong to $J$. Thus $K_0$ is a subcomplex of $J$.

We next verify the link condition. For every nonisolated vertex $v$ of $K_0$, each neighbour $w$ satisfies $uvw\in J$, so $uw$ is an edge of $L_J(v)$. Hence all neighbours of $v$ lie in the connected component of $L_J(v)$ containing $u$. Thus $K_0$ satisfies the link condition. Since $K_0$ is a subdivision of $F$, fix a homeomorphism $h_0:|F|\to|K_0|$ taking vertices to vertices and edges to the corresponding paths.

\paragraph{Construction of $K_j$ and $h_j$, given $K_{j-1}$ and $h_{j-1}$.} Suppose that $K_{j-1}\subseteq J$ and $h_{j-1}:|X_{j-1}|\to|K_{j-1}|$ have been constructed. Consider the next collapse $X_j\searrow X_{j-1}$ in the chosen sequence. It deletes a free edge $ab$ and its unique incident triangle $abc$. Thus the two-edge path $acb$ belongs to $X_{j-1}$, and the reverse step consists of adding $ab$ and $abc$ back. Since $h_{j-1}$ is a homeomorphism taking edges to paths, the image of $acb$ is a simple path $P=x_0x_1\cdots x_\ell$ in $K_{j-1}$, where $\ell\ge2$. Put $M_{j-1}=v(K_{j-1})$. Since $P$ is simple, $\ell\le M_{j-1}-1$.

We claim that Lemma~\ref{lem:disk-extension} applies to $K_{j-1}$ and $P$. Indeed, the inductive bound
\[
v(K_{j-1})\le
(v(F)+e(F)D)(D+1)^{j-1}
\]
gives
\[
M_{j-1}+\ell D
\le (D+1)M_{j-1}
\le (v(F)+e(F)D)(D+1)^j.
\]
Since $q=f(X)$ is fixed and $D=O((\log n)^3)$, we have
\[
(v(F)+e(F)D)(D+1)^q
=O_X((\log n)^{3(q+1)})<n^{\delta/4}
\]
for sufficiently large $n$. The required size condition therefore holds at every step.

Apply Lemma~\ref{lem:disk-extension} to obtain a triangulated disk $\Delta\subseteq J$ with $\Delta\cap K_{j-1}=P$, such that $K_j=K_{j-1}\cup\Delta$ satisfies the link condition and $\Delta$ has at most $\ell D$ vertices outside $K_{j-1}$.

Let $P'$ be the complementary boundary path of $\Delta$. Map the restored edge $ab$ homeomorphically onto $P'$, matching its endpoints with their images under $h_{j-1}$. Together with $h_{j-1}$ on the path $acb$, this defines a homeomorphism from the boundary of the triangle $abc$ onto $\partial\Delta$. This boundary homeomorphism extends to a homeomorphism from the closed triangle $abc$ onto $\Delta$. Since $\Delta\cap K_{j-1}=P$, the extension agrees with $h_{j-1}$ on the intersection. Gluing the two maps therefore gives a homeomorphism $h_j:|X_j|\to|K_j|$ extending $h_{j-1}$.

Finally, the bound on the number of new vertices gives
\[
\begin{aligned}
v(K_j)
&\le v(K_{j-1})+\ell D\le (D+1)v(K_{j-1})\\
&\le (v(F)+e(F)D)(D+1)^j,
\end{aligned}
\]
completing the induction.

After $q$ steps, $K_q\subseteq J\subseteq H$ and $h_q:|X|\to|K_q|$ is a homeomorphism. Thus every $n$-vertex complex with at least $n^{2+\delta}$ triangles contains a subcomplex homeomorphic to $|X|$. Consequently, $\exhom(n,X)<n^{2+\delta}$. Since $\delta<\varepsilon$, this gives $\exhom(n,X)=o(n^{2+\varepsilon})$, as required. \qed

\section*{Acknowledgements}

The authors are supported by the National Natural Science Foundation of China under Grant Nos.~12571352 and 12231014, and the Fundamental Research Funds for the Central Universities.

During the preparation of this manuscript, the authors used OpenAI's ChatGPT (GPT-6 Astra) as an auxiliary tool for exploratory mathematical discussions, checking calculations, and improving the exposition. After using this tool, the authors reviewed and edited the content and take full responsibility for the content of the manuscript.

\end{document}